\documentclass[11pt,a4paper]{article}
\usepackage{authblk}
\usepackage[T1]{fontenc}
\usepackage{lmodern}
\usepackage{amsmath,amssymb,amsthm}
\usepackage[margin=24.5mm,top=23mm,bottom=24mm]{geometry}
\usepackage{enumitem}
\usepackage[hidelinks]{hyperref}
\usepackage{microtype}
\setlist{topsep=5pt,itemsep=3pt,parsep=1pt}
\numberwithin{equation}{section}
\hypersetup{pdftitle={On the inverse problem of Halmos: a counterexample with annular spectrum},pdfauthor={Catalin Badea and Ryan O'Loughlin}}

\newtheorem{mainthm}{Theorem}

\newtheorem{theorem}{Theorem}[section]
\newtheorem{lemma}[theorem]{Lemma}
\newtheorem{proposition}[theorem]{Proposition}
\newtheorem{corollary}[theorem]{Corollary}
\theoremstyle{remark}
\newtheorem{remark}[theorem]{Remark}
\newcommand{\Z}{\mathbb Z}
\newcommand{\N}{\mathbb N}
\newcommand{\cE}{\mathcal E}          
\newcommand{\cD}{\mathcal D}          
\newcommand{\C}{\mathbb C}
\newcommand{\cP}{\mathcal P}          
\newcommand{\cB}{\mathcal B}          
\newcommand{\cW}{\mathcal W}          
\newcommand{\bM}{\mathbb M}           
\newcommand{\cL}{\mathcal L}          
\newcommand{\Lat}{\operatorname{Lat}}
\newcommand{\hT}{\widehat T}          
\newcommand{\tP}{\widetilde P}
\newcommand{\io}{\iota}
\newcommand{\norm}[1]{\left\lVert #1\right\rVert}
\newcommand{\ip}[2]{\langle #1,#2\rangle}
\newcommand{\co}[1]{[z^{#1}]}                 
\newcommand{\wh}{\widehat}
\newcommand{\wt}{\widetilde}
\DeclareMathOperator{\Rea}{Re}
\DeclareMathOperator{\dist}{dist}
\newcommand{\R}{\mathbb R}
\newcommand{\bT}{\mathbb T}
\newcommand{\cN}{\mathcal N}          
\newcommand{\fS}{\mathfrak S}         
\newcommand{\fV}{\mathfrak V}
\newcommand{\fC}{\mathfrak C}         
\newcommand{\dbar}{\overline\partial}
\allowdisplaybreaks[2]
\title{On the third problem of Halmos:\\ a counterexample with annular spectrum}
\author[1,2]{Catalin Badea}
\author[1]{Ryan O'Loughlin}
\affil[1]{Department of Mathematics and Statistics, University of Reading,
Whiteknights, Reading RG6~6AX, United Kingdom}
\affil[2]{UMR 8524 -- Laboratoire Paul Painlev\'e, Universit\'e de Lille, France}
\affil[ ]{\texttt{c.badea@reading.ac.uk} \quad \texttt{cbadea@univ-lille.fr} \quad
\texttt{r.d.oloughlin@reading.ac.uk}}
\affil[ ]{\url{https://www.reading.ac.uk/maths-and-stats/staff/catalin-badea}}
\affil[ ]{\url{https://www.ryanoloughlin.co.uk/}}
\date{}
\begin{document}
\maketitle
\begin{abstract}
For every $0<\varrho<1$ and every $\varepsilon>0$ we construct an
invertible operator $A$ on a Hilbert space with spectrum
$\{z\in\C:\varrho\le |z|\le1\}$ such that $\norm A\le1+\varepsilon$
and $\norm{A^{-1}}=1/\varrho$. Every positive power of $A$ has only
the trivial closed invariant subspaces, whereas every negative power
has non-trivial ones. This gives a negative answer to the inverse
problem of Halmos. All the positive powers generate the same weakly
closed unital algebra. For all non-zero vectors $x$ and $y$, the
sequence $(\ip{A^nx}{y})$ admits no polynomial upper bound, even along
an arithmetic progression. For the negative powers the inclusion of the
lattices of invariant subspaces is equivalent to divisibility of the
exponents. As $L$ ranges over the non-trivial closed subspaces, the
sets $\{j\in\Z:A^{-j}L\subseteq L\}$ are precisely the additive
submonoids of the non-negative integers. The lattice of invariant
subspaces of $A^{-1}$ contains a copy of the
lattice of all closed subspaces of a Hilbert space. 
Finally, starting from a transitive contraction whose spectrum is a
proper arc of the unit circle, we obtain a transitive Ritt contraction
whose inverse is intransitive.
\end{abstract}

\noindent\textbf{2020 Mathematics Subject Classification.} Primary 47A15.
Secondary 47A10, 47A60, 47L05, 30C20.

\noindent\textbf{Keywords.} Inverse problem of Halmos, invariant subspace,
multiplication operator, powers of an operator, commutant, Laurent
polynomials, additive monoids, hyperreflexivity, Ritt operator.

\section{Introduction}\label{intro}

\subsection{The inverse problem}
In 1970 Halmos~\cite{Halmos} formulated ten problems on bounded linear
operators on a separable, infinite-dimensional, complex Hilbert space.
The third of these problems is the following.

\begin{quote}
\emph{The inverse problem.} If an invertible operator $T$ has a
non-trivial closed invariant subspace, must $T^{-1}$ also have one?
\end{quote}

\noindent
Halmos attributes this question to R.\,G.~Douglas~\cite[p.~898]{Halmos}.
We denote by $\Lat S$ the lattice of closed invariant subspaces of
$S$. We call $S$ \emph{transitive} if this lattice is trivial, and
\emph{intransitive} otherwise. Let $A$ be invertible and $M\in\Lat A$.
Then $M\in\Lat A^{-1}$ if and only if $AM=M$. Thus, if $A^{-1}$ is
transitive and $M$ is non-trivial, we have $A^{j+1}M\subsetneq A^jM$
for every $j\in\Z$.

Transitive operators on a separable infinite-dimensional Hilbert
space have recently been constructed in~\cite{Claude}; see also \cite{Badea1, Badea2,Tao}.
Affirmative answers to the inverse problem for several classes of
operators are given in~\cite{CFJ,JFJ}; see also~\cite{FHJZ,JJW,JJW2}.
In 2007 the
inverse problem was described in~\cite{FJKP} as the only one of the
ten problems of~\cite{Halmos} which was still open.
Tomar~\cite[Remark~2.5]{Tomar} points out the observation on the
subspaces $A^jM$ made above, and mentions two recent announcements of
a negative answer. In the
example announced by Lin~\cite{Lin} the spectrum is the unit circle.
The construction of~\cite{Spectra} starts from a transitive
contraction with spectrum $[0,1]$ and uses a result of Foia\c{s} and
Pearcy~\cite{FP}.

One can also start from the contraction $C$ with $\sigma(C)=\{1\}$
and $\Lat C=\{0,H\}$ announced by Kmita and
Lizama~\cite[Theorem~A]{KL2}. Indeed $C$ is completely non-unitary,
since it is transitive and a unitary operator with spectrum $\{1\}$
is the identity. Since $1\in\sigma(C)$, we have $C\in(\mathcal P)$
in the notation of~\cite{FP}. In the proof of Corollary~5.3 on
p.~199 of~\cite{FP}, the authors construct an invertible contraction
$U=h(C)$ for which $\Lat U^{-1}=\Lat C$, whereas $\Lat U$ contains
a copy of the lattice of all closed subspaces of $H$ disjoint from
$\Lat C$. Thus it is $U^{-1}$ which is transitive in this example.

In the present paper we construct a different counterexample $A$ in the commutant
of the first multiplication operator $T$ of~\cite[Theorem~A]{BO}.
This operator $T$ is quasinilpotent and transitive, and its square is
intransitive. The spectrum of our counterexample $A$ is a prescribed
annulus, its norm and the norm of its inverse are controlled, and a
good deal can be said about the invariant subspaces and the weakly
closed algebras of its powers. We use the properties of $T$ proved
in~\cite{BO}. Section~\ref{negative} gives a direct proof of the
assertions about the negative powers.

\subsection{The main result}
We denote by $\{S\}'$ the commutant of $S$ and by $\cW(S)$ the closure
of the unital algebra of polynomials in $S$ in the weak operator
topology. We write $\cP=\C[z]$ and $\mathbb D=\{z\in\C:|z|<1\}$.
We denote by $H^\infty$ the algebra of bounded holomorphic functions
on $\mathbb D$, with the supremum norm. Inner products are linear in
the first variable. Throughout the paper
$H$ is the Hilbert space on which $T$ acts. We recall its construction
in Section~\ref{model}.

\begin{mainthm}[A negative answer to the inverse problem]\label{thm:inverse}
Let $0<\varrho<1$ and $\varepsilon>0$. There is an invertible operator
$A$ on $H$, which belongs to $\cW(T^3)$, with the following
properties.
\begin{enumerate}[label=\textup{(\roman*)},ref=\roman*]
\item\label{I:spec} $\sigma(A)=\{z\in\C:\ \varrho\le|z|\le1\}$,
$\norm A\le1+\varepsilon$ and $\norm{A^{-1}}=1/\varrho$.
\item\label{I:pos} $\cW(A^k)=\cW(T^3)$ for every $k\ge1$. In
particular every positive power of $A$ is transitive.
\item\label{I:neg} Every negative power of $A$ is intransitive. More
precisely, $\Lat A^{-i}\subseteq\Lat A^{-j}$ if and only if $i$
divides $j$, and $\cW(A^{-1})$ is completely isometrically isomorphic
to $H^\infty$.
\end{enumerate}
\end{mainthm}

Thus $A^{-1}$ is an invertible operator with non-trivial closed
invariant subspaces whose inverse $A$ has none. Equivalently, there is
an inner product on the Laurent polynomials for which multiplication
by $z$ is bounded and invertible, multiplication by $z^{-1}$ is
transitive, and the polynomials are not dense
(Proposition~\ref{laurent} and Theorem~\ref{negpowers}). Taking
$\varrho$ close to $1$ and $\varepsilon$ small we see that the
condition number $\norm A\,\norm{A^{-1}}$ can be arbitrarily close
to one. It cannot be equal to one, because an invertible operator
with condition number one is a multiple of a unitary operator, and
unitary operators are intransitive.

The bound $\norm A\le1+\varepsilon$ cannot be replaced by
$\norm A\le1$. Indeed, by the theorem of Brown, Chevreau and
Pearcy~\cite[Corollary~1.2]{BCP}, a contraction whose spectrum
contains the unit circle is intransitive. In fact, for the operator
constructed here, no sequence $(\ip{A^nx}{y})$ with non-zero vectors
$x,y$ admits a polynomial upper bound, even along an arithmetic
progression (Theorem~\ref{inverse}(\ref{in:growth})).

If the spectrum of an invertible operator $A$ does not
separate $0$ from infinity, then $A$ and $A^{-1}$ have the same
invariant subspaces (Proposition~\ref{obstruction}). This applies to
every invertible operator in the norm closed algebra generated by a
quasinilpotent operator and the identity. For instance $I+T^2$ is an
invertible operator whose invariant subspaces are those of $T^2$, and
they are also those of its inverse. Thus a counterexample to the
inverse problem cannot be obtained from $T$ by the holomorphic
functional calculus. It can be found in the weakly closed algebra
generated by $T$.

\subsection{The negative powers}
More can be said about the intransitive side of the example. We need
some notation. Let $\N_0=\{0,1,2,\dots\}$. An \emph{additive
submonoid} of $\N_0$ is a subset $\Gamma\subseteq\N_0$ such that
$0\in\Gamma$ and $\Gamma+\Gamma\subseteq\Gamma$. For an invertible
operator $U$ and a closed subspace $L$ let
\[
 \Gamma_U(L)=\{j\in\Z:\ U^jL\subseteq L\},
\]
which is a submonoid of the additive group $\Z$. For an operator $S$
and an additive submonoid $\Gamma$ of $\N_0$ let
\[
 \cW_\Gamma(S)=\overline{\operatorname{span}}^{\,\mathrm{WOT}}\{S^n:\ n\in\Gamma\},
 \qquad
 H^\infty_\Gamma=\{h\in H^\infty:\ \co n(h)=0\ \text{for all }n\in\N_0\setminus\Gamma\},
\]
where $\co n(h)$ is the coefficient of $z^n$ in the Taylor series of
$h$. Both are unital algebras, $\cW_{\N_0}(S)=\cW(S)$ and
$\cW_{k\N_0}(S)=\cW(S^k)$ for $k\ge1$. The dimension of a Hilbert
space is the cardinality of an orthonormal basis, and $M\ominus M'$
denotes the orthogonal complement of $M'$ in $M$. 

Let $\mathcal S$ be a linear space of operators on a Hilbert space.
For an operator $R$ let $\dist(R,\mathcal S)$ be the distance from $R$
to $\mathcal S$ in the operator norm, and let
\[
 r_{\mathcal S}(R)=\sup\bigl\{|\ip{Rx}{y}|:\ \norm x\le1,\ \norm y\le1,\
 \ip{Sx}{y}=0\text{ for all }S\in\mathcal S\bigr\}.
\]
Then $r_{\mathcal S}(R)\le\dist(R,\mathcal S)$. The space
$\mathcal S$ is \emph{reflexive} if $r_{\mathcal S}(R)=0$ implies
$R\in\mathcal S$, and \emph{hyperreflexive with constant} $\kappa$ if
$\dist(R,\mathcal S)\le\kappa\,r_{\mathcal S}(R)$ for every operator
$R$. For a unital algebra, $r_{\mathcal S}(R)=0$ means that $R$ leaves
invariant all the closed subspaces that are invariant under the
algebra.

\begin{mainthm}[The negative powers]\label{thm:negative}
Let $A$ be the operator constructed in the proof of
Theorem~\textup{\ref{thm:inverse}}, and let
$\mathcal C=\varrho A^{-1}$, which is a contraction of norm one.
\begin{enumerate}[label=\textup{(\roman*)},ref=\roman*]
\item\label{II:alg} There is a completely isometric isomorphism
$h\mapsto h(\mathcal C)$ of $H^\infty$ onto $\cW(A^{-1})$ which
extends the polynomial functional calculus of $\mathcal C$. For every
additive submonoid $\Gamma$ of $\N_0$ it maps $H^\infty_\Gamma$ onto
$\cW_\Gamma(A^{-1})$. In particular $\cW(A^{-k})$ corresponds to the
functions of the form $g(z^k)$ with $g\in H^\infty$, and
$\cW(A^{-j})\subseteq\cW(A^{-i})$ if and only if $i$ divides $j$.
If $j\notin\Gamma$, the distance from $A^{-j}$ to
$\cW_\Gamma(A^{-1})$ is equal to $\norm{A^{-j}}=\varrho^{-j}$. Every
linear subspace of $\cW(A^{-1})$ which is closed in the weak operator
topology is hyperreflexive with constant at most $3$. In particular
each of the algebras $\cW_\Gamma(A^{-1})$ is reflexive.
\item\label{II:int} There is a closed subspace $M$ of $H$ such that
$A^{-1}M\subsetneq M$ and $\dim(M\ominus A^{-1}M)=\aleph_0$. The
closed subspaces $L$ with $A^{-1}M\subseteq L\subseteq M$ form a
sublattice of $\Lat A^{-1}$ which is isomorphic to the lattice of all
closed subspaces of $H$, and each of them is invariant under every
negative power of $A$.
\item\label{II:mon} As $L$ ranges over the non-trivial closed subspaces
of $H$, the sets $\Gamma_{A^{-1}}(L)$ are precisely the additive
submonoids of $\N_0$. If $\Gamma=\Gamma_{A^{-1}}(L)\ne\{0\}$ and
$d=\gcd(\Gamma\setminus\{0\})$, there is a unique cardinal $m$,
$1\le m\le\aleph_0$, such that
\[
 \dim(L\ominus A^{-n}L)=\frac nd\,m
 \qquad(n\in\Gamma\setminus\{0\}).
\]
For each such $\Gamma$ every one of these values of $m$ occurs.
\item\label{II:comm} $\{A^k\}'=\cW(T)$ for every
$k\in\Z\setminus\{0\}$, and no power $A^k$, $k\in\Z\setminus\{0\}$,
has a non-trivial closed hyperinvariant subspace. Moreover
\[
 \cW(A^{-1})\subsetneq\cW(A)=\cW(T^3)\subseteq\{A\}'=\{A^{-1}\}'=\cW(T).
\]
\end{enumerate}
\end{mainthm}

For instance, by part~(\ref{II:mon}) there is a closed subspace which
is invariant under $A^{-2}$ and $A^{-3}$ but not under $A^{-1}$.
All the algebras $\cW(A^k)$, $k\ge1$, coincide, whereas the algebras
$\cW(A^{-k})$ are pairwise distinct. The commutants do not detect
this difference.

Some of these properties are shared by all counterexamples to the
inverse problem. In Section~\ref{general} we show by elementary means
that, for \emph{every} invertible operator $U$ which has a closed
invariant subspace $M$ with $UM\ne M$, the inclusion
$\Lat U^i\subseteq\Lat U^j$ is equivalent to the divisibility of $j$
by $i$, and every additive submonoid of $\N_0$ is of the form
$\Gamma_U(L)$ (Theorem~\ref{lattice}). This applies to $U=A^{-1}$
whenever $A$ is transitive and $A^{-1}$ is not. In particular the
divisibility law in Theorem~\ref{thm:inverse}(\ref{I:neg}) is an
automatic consequence of the fact that $A$ is transitive and
$A^{-1}$ is intransitive. What is specific to the present example is
the subspace $M$ of part~(\ref{II:int}), for which $M\ominus A^{-1}M$
is infinite-dimensional, and the description of the algebras in
part~(\ref{II:alg}).

\subsection{The real field and power bounded operators}
The polynomials which define the inner product of $H$ have real
coefficients. The closure $H_\R$ in $H$ of the polynomials with real
coefficients is a real Hilbert space, and $H=H_\R\oplus iH_\R$
(Section~\ref{model}). For an operator on a real Hilbert space, $\Lat$
refers to the closed real subspaces.

\begin{mainthm}[The real field]\label{thm:real}
The operator $A$ constructed in the proof of
Theorem~\textup{\ref{thm:inverse}} and its inverse map $H_\R$ into
itself. Let $A_\R$ be the restriction of $A$ to $H_\R$. Then $A_\R$
is an invertible operator on the real Hilbert space $H_\R$ with
$\norm{A_\R}=\norm A$ and $\norm{A_\R^{-1}}=1/\varrho$, and the
following hold.
\begin{enumerate}[label=\textup{(\roman*)},ref=\roman*]
\item\label{III:pos} Every positive power of $A_\R$ is transitive.
\item\label{III:neg} For positive integers $i$ and $j$,
$\Lat A_\R^{-i}\subseteq\Lat A_\R^{-j}$ if and only if $i$ divides
$j$. In particular every negative power of $A_\R$ is intransitive.
\item\label{III:mon} There is a closed subspace $M$ of $H_\R$ such
that $A_\R^{-1}M\subsetneq M$ and
$\dim(M\ominus A_\R^{-1}M)=\aleph_0$. The assertions of
Theorem~\textup{\ref{thm:negative}(\ref{II:mon})} hold for the closed
subspaces of $H_\R$ and the operator $A_\R^{-1}$.
\end{enumerate}
\end{mainthm}

Thus the inverse problem has a negative answer on real Hilbert spaces
as well. The examples of~\cite{BO} for the $T^2$-problem also work
over the real field.

We now turn to a question which is suggested by
Theorem~\ref{thm:inverse}. One may ask whether there is a
\emph{power bounded} transitive invertible operator with intransitive
inverse. As stated, the question has an immediate answer. Multiplying
$A$ by a scalar $c$ with $0<|c|<1$ gives an operator of spectral
radius less than one, which is therefore power bounded, and this
preserves the invariant subspaces of every integer power. The
interesting question is whether one can also require the spectral
radius to be equal to one. For a contraction the full annulus of
Theorem~\ref{thm:inverse} is then impossible, by the theorem of Brown,
Chevreau and Pearcy. A different spectrum is needed.

Recall that an operator $X$ is a \emph{Ritt operator} if its spectrum
is contained in the closed unit disc and
$\sup_{|\lambda|>1}|\lambda-1|\,\norm{(\lambda I-X)^{-1}}<\infty$. By
a theorem of Nagy and Zem\'anek~\cite{NZ} and of
Lyubich~\cite{Lyu}, this holds if and only if $X$ is power bounded
and $\sup_{n\ge1}n\norm{X^n-X^{n+1}}<\infty$. The
next theorem uses as its input a transitive contraction whose
spectrum is a proper closed arc of the unit circle
$\bT=\{z\in\C:|z|=1\}$. The existence of such contractions has
recently been announced by Kmita and Lizama~\cite[Theorem~D(i)]{KL2}
and in~\cite[Theorem~1.1]{Spectra}. Theorem~\ref{thm:ritt} below
depends on this input. The other results of this paper do not.

\begin{mainthm}[A transitive Ritt contraction with intransitive inverse]\label{thm:ritt}
Suppose that there is a transitive contraction $G$ on a separable
infinite-dimensional Hilbert space whose spectrum is a proper closed
arc of $\bT$. Let $0<\varrho<1$ and
$s(u)=1-(1-\varrho)\sqrt{u/(1+u)}$ for $u\ge0$. There is an invertible
contraction $X\in\cW(G)$ with the following properties.
\begin{enumerate}[label=\textup{(\roman*)},ref=\roman*]
\item\label{IV:spec} $\norm X=1$, $\norm{X^{-1}}=1/\varrho$ and
\[
 \sigma(X)=\{s(u)e^{iu}:\ u\ge0\}\cup\{z\in\C:\ |z|=\varrho\}.
\]
In particular the spectral radius of $X$ is equal to one, and
$\sigma(X)\cap\bT=\{1\}$.
\item\label{IV:pos} $\cW(X^k)=\cW(G)$ for every $k\ge1$. In
particular every positive power of $X$ is transitive.
\item\label{IV:ritt} $X$ is a Ritt operator. More precisely,
$|\lambda-1|\,\norm{(\lambda I-X)^{-1}}\le2+4/(1-\varrho)$ for
$|\lambda|>1$, and
\[
 \lim_{n\to\infty}n^j\norm{X^n(I-X)^j}=\Bigl(\frac je\Bigr)^j
 \qquad(j\ge1).
\]
The powers of $X$ and of $X^*$ tend to zero in the strong operator
topology.
\item\label{IV:neg} Every negative power of $X$ is intransitive. The
assertions \textup{(\ref{II:alg})}, \textup{(\ref{II:int})}
and~\textup{(\ref{II:mon})} of Theorem~\textup{\ref{thm:negative}}
hold with $X$ in place of $A$ and with the contraction $\varrho X^{-1}$
in place of $\mathcal C$.
\end{enumerate}
\end{mainthm}

The spectrum of $X$ is the union of a circle and of a spiral which
starts at the point $1$ and winds around this circle. The operator
$X$ is obtained from $G$ by a conformal map of the disc onto a thin
strip along this spiral. This is a variant of the exterior spiral of
Foia\c{s} and Pearcy~\cite[pp.~198--199]{FP}. The strip approaches the
point $1$ tangentially to the radius, which gives the Ritt property,
and its angular width tends to zero at the other end, which allows us
to recover $G$ from every positive power of $X$.

The limit in~(\ref{IV:ritt}) is equal to $1/e$ for $j=1$, and this is
the smallest possible value. Indeed, Kalton, Montgomery-Smith,
Oleszkiewicz and Tomilov~\cite[Theorem~3.1]{KMOT} proved the
following: if $T$ is an operator on a Banach space and
$\limsup_nn\norm{T^n-T^{n+1}}<1/e$, then the space is the direct sum
of two closed $T$-invariant subspaces, $T$ is the identity on the
first one, and the restriction of $T$ to the second one has spectral
radius less than one. If $T$ is transitive, then one of these two
subspaces is zero. It is the first one, because the identity operator
is intransitive, and so the spectral radius of $T$ is less than one.
Consequently
\[
 \limsup_{n\to\infty}\,n\norm{T^n-T^{n+1}}\ge\frac1e
\]
for every transitive operator $T$ whose spectral radius is at least
one, and the operator $X$ attains this bound.
Remark~\ref{rittrem} contains the corresponding limits for the
differences $X^n-X^m$.

\subsection{The ideas of the proof}
We construct $A$ as the strong limit of operators
\[
 A_j=I+\psi_j(T^3),\qquad \psi_j(0)=0,\quad \psi_j'(0)\ne0,
\]
where the $\psi_j$ are polynomials. The adjoints converge strongly as
well. Since $T$ is quasinilpotent, each $A_j$ has spectrum $\{1\}$ and
the same invariant subspaces as its inverse
(Corollary~\ref{noinverse}). Thus the counterexample appears only in
the limit.

\emph{The step from $A_j$ to $A_{j+1}$.} In passing from $A_j$ to
$A_{j+1}$ we change the action on a given finite-dimensional space
very little and introduce a common approximate eigenvector of
$A_{j+1}$ and $A_{j+1}^*$ for a prescribed point of the annulus and
its conjugate (Lemma~\ref{extension}). This is possible because of the
structure of the model of~\cite{BO}. At each level the space is divided
into a large number of blocks, and two distinguished blocks carry the
space of the preceding level. On the distinguished blocks we retain
the old operator, up to a small error (Lemma~\ref{two}). On the other blocks we install a
function of a nilpotent matrix which has approximate eigenvectors at
all the points of the unit disc (Section~\ref{discsec}).

\emph{Why polynomials in $z^3$.} Both operations have to be performed
by polynomials in $T$. In~\cite{BO} the monomial
$y_n(z)=(m_n/a_n)z^{d_{n-1}}$ reproduces the old operator on the two
distinguished blocks only up to a sign, and the sign is different on
the two blocks. The square of $y_n$ reproduces the square of the old
operator on both blocks. Hence the old action of a polynomial can be retained, up to a
small error, if the polynomial is divisible by $z^2$, by replacing one
factor $z^2$ with $y_n(z)^2$. Polynomials in $z^2$ are of no use, since $T^2$ is
intransitive. We therefore work with polynomials in $z^3$. At the odd
levels the dimension $d_{n-1}$ of the preceding space is congruent to
$1$ modulo $3$. This permits us both to retain the old action on the
distinguished blocks and to prescribe the new approximate eigenvalues
by means of polynomials in $z^3$. At the even levels we do not change the polynomial.

\emph{Recovering $T^3$.} Since $\psi_j'(0)\ne0$, the polynomial
$\psi_j$ has a local inverse $\phi_j$ at zero, and
$T^3=\phi_j(A_j-I)$ by the holomorphic functional calculus. Using the
rapid decay of the norms $\norm{T^{d_n}}$, we obtain polynomials $q$
in any prescribed power of $z$, with small coefficients, for which
$q(A_j)$ approximates $T^3$ in norm (Lemma~\ref{peak}). Since such a
polynomial is small on the closed unit disc, the operators $q(A_i)$
remain under control at all the later steps $i\ge j$. In the limit we
recover $T^3$ in the strong$^*$ operator topology from every positive
power of $A$. This gives $\cW(A^k)=\cW(T^3)$, and the transitivity of
$A^k$, since $T^3$ is transitive. The same polynomials show that the
sequences $(\ip{A^nx}{y})$ with $x,y\ne0$ admit no polynomial upper
bound.

\emph{The negative powers.} On the inner circle of the annulus the
approximate eigenvectors of $A$ give approximate eigenvectors of the
contraction $\varrho A^{-1}$ on the unit circle, and the theorem of
Brown, Chevreau and Pearcy~\cite{BCP} applies. The points in the
interior of the annulus give us more. They allow us to represent
functionals in the closed linear span of the point evaluations on the
disc by pairs of vectors (Proposition~\ref{dualprop}). We use this to
describe the algebras and the lattices of the negative powers, and to
prove distance formulas which imply that these algebras are reflexive
(Proposition~\ref{reflexive}).

\emph{The real field and the Ritt contraction.} All the choices in
the construction of $A$ can be made with real coefficients, and the
functionals which we need can be represented by pairs of real vectors
(Section~\ref{realsec}). The operator $X$ of Theorem~\ref{thm:ritt}
is of a different nature. It is a function of a transitive contraction
whose spectrum lies on the unit circle. Its negative powers are
treated by means of the same Proposition~\ref{dualprop}
(Section~\ref{rittsec}).

\subsection{Organisation}
In Section~\ref{general} we discuss the spectral obstruction, the
powers which leave a subspace invariant and a formulation of the
inverse problem in terms of the Laurent polynomials. In
Section~\ref{model} we recall the construction of the operator $T$
and the facts from~\cite{BO} which we use. Section~\ref{discsec}
provides polynomials in the finite matrices of the model which have
approximate eigenvectors at prescribed points of the disc. The
operator $A$ is constructed in Section~\ref{construction}. The
negative powers are studied in Section~\ref{negative}, where the
proofs of Theorems~\ref{thm:inverse} and~\ref{thm:negative} are
completed. Section~\ref{realsec} treats the real field, and
Section~\ref{rittsec} contains the construction of the Ritt
contraction of Theorem~\ref{thm:ritt}.

\section{Three general observations}\label{general}
\subsection{A spectral obstruction}
For the following well-known observation see~\cite{DFP}
and~\cite[Proposition~2.6]{JFJ}. It shows that the spectrum of a
counterexample to the inverse problem must separate $0$ from infinity.

\begin{proposition}\label{obstruction}
Let $A$ be an invertible operator on a Banach space, and suppose that
$0$ belongs to the unbounded component of $\C\setminus\sigma(A)$. Then
$A^{-1}$ is a limit in norm of polynomials in $A$, and $A$ is a limit
in norm of polynomials in $A^{-1}$. In particular $\Lat A=\Lat A^{-1}$.
\end{proposition}

\begin{proof}
Let $\mathcal R$ be the norm closure of $\C[A]$. The image of
$(\lambda I-A)^{-1}$ in the quotient Banach space of operators
modulo $\mathcal R$ is holomorphic on the resolvent set. It vanishes
for $|\lambda|>\norm A$ by the Neumann series, hence throughout the
unbounded component. At $\lambda=0$ this gives $A^{-1}\in\mathcal R$.
On the Riemann sphere, inversion interchanges $0$ and $\infty$ and
maps $\sigma(A)$ onto $\sigma(A^{-1})$. The hypothesis therefore holds
also for $A^{-1}$. The two norm closed unital algebras coincide, and
so do their invariant subspaces.
\end{proof}

\begin{corollary}\label{noinverse}
Let $S$ be a quasinilpotent operator, and let $A$ be an invertible
operator in the norm closed unital algebra generated by $S$. Then the
spectrum of $A$ is a single point, and $\Lat A=\Lat A^{-1}$. In
particular
\[
 \Lat(I+T^2)=\Lat T^2=\Lat\bigl((I+T^2)^{-1}\bigr)
\]
for the operator $T$ of \cite[Theorem~A]{BO}.
\end{corollary}

\begin{proof}
Let $\mathfrak B$ be the norm closed unital algebra generated by $S$.
It is a commutative Banach algebra in which $S$ is quasinilpotent.
Hence every character of $\mathfrak B$ vanishes at $S$, and
$\mathfrak B$ has only one character $\omega$, which is the continuous
extension of $p(S)\mapsto p(0)$. Therefore the spectrum of $A$ in
$\mathfrak B$ is $\{\omega(A)\}$, and it contains $\sigma(A)$. So
$\sigma(A)=\{\omega(A)\}$ with $\omega(A)\ne0$, and
Proposition~\ref{obstruction} applies. For the last assertion note
that a subspace is invariant under $I+T^2$ if and only if it is
invariant under $T^2$.
\end{proof}

\begin{remark}\label{hole}
The proof of Proposition~\ref{obstruction} gives more. Let $S$ be an
operator on a Banach space, and let $\lambda$ and $\mu$ belong to the
same component of $\C\setminus\sigma(S)$. Then the resolvents
$(S-\lambda I)^{-1}$ and $(S-\mu I)^{-1}$ generate the same norm
closed unital algebra. Indeed, let $\mathcal R_\mu$ be the algebra
generated by $(S-\mu I)^{-1}$. By the Neumann series it contains
$(S-\lambda' I)^{-1}$ for $\lambda'$ near $\mu$, and the quotient
argument shows that it contains $(S-\lambda I)^{-1}$. Now interchange
$\lambda$ and $\mu$.

For the operator $A$ of Theorem~\ref{thm:inverse} this has the
following consequence. If $|\lambda|<\varrho$, then
$\cW((A-\lambda I)^{-1})=\cW(A^{-1})$, and if $|\lambda|>1$, then
$\cW((A-\lambda I)^{-1})=\cW(A)$, by Proposition~\ref{obstruction}
applied to $A-\lambda I$. Since $\Lat(A-\lambda I)=\Lat A$, the
operator $A-\lambda I$ is transitive with intransitive inverse for
every $\lambda$ in the hole of the spectrum, whereas its inverse is
transitive for every $\lambda$ in the unbounded component of the
resolvent set.
\end{remark}

\subsection{The powers which leave a subspace invariant}\label{ss:lattice}
We now describe, for an arbitrary counterexample to the inverse
problem, how the invariant subspaces of the powers of the intransitive
operator are related. The arguments are elementary. The first
assertion of the following proposition is the observation of
Tomar~\cite[Remark~2.5]{Tomar} which was mentioned in the
Introduction.

\begin{proposition}\label{chains}
Let $A$ be a transitive invertible operator on a separable
infinite-dimensional Hilbert space such that $U=A^{-1}$ is
intransitive, and let $M$ be a non-trivial closed invariant subspace
of $U$.
\begin{enumerate}[label=\textup{(\alph*)},ref=\alph*]
\item\label{ch:chain} The subspaces $U^kM$, $k\in\Z$, are non-trivial
members of $\Lat U$, and $U^{k+1}M\subsetneq U^kM$ for every $k\in\Z$.
In particular $\Lat U$ has no minimal and no maximal non-trivial
element.
\item\label{ch:limits} The intersection of the subspaces $U^kM$,
$k\ge0$, is $\{0\}$, and the union of the subspaces $U^{-k}M$,
$k\ge0$, is dense.
\item\label{ch:eig} The operators $U$ and $U^*$ have no eigenvalues,
and the spectrum of $U$ is a connected set which separates $0$ from
infinity.
\item\label{ch:hyper} No power $U^k$, $k\in\Z\setminus\{0\}$, has a
non-trivial closed hyperinvariant subspace.
\end{enumerate}
\end{proposition}

\begin{proof}
(\ref{ch:chain}) Equality $UM=M$ would imply invariance under
$A=U^{-1}$. Applying the isomorphism $U^k$ to $UM\subsetneq M$ gives
$U(U^kM)\subsetneq U^kM$ for all $k\in\Z$. In particular $UM$ and
$U^{-1}M$ are non-trivial members of $\Lat U$ strictly below and
above $M$, respectively.

(\ref{ch:limits}) The closed subspace $M_\infty=\bigcap_{k\ge0}U^kM$
satisfies $UM_\infty=\bigcap_{k\ge1}U^kM=M_\infty$, because $U$ is
bijective and the subspaces $U^kM$ decrease. So $M_\infty$ is
invariant under $A$, and it is not the whole space. Hence
$M_\infty=\{0\}$. Similarly the closure of the union of the subspaces
$U^{-k}M$ is a non-zero closed subspace which is invariant under
$A=U^{-1}$, so it is the whole space.

(\ref{ch:eig}) An eigenvector of $U$ or of $U^*$ is an eigenvector of
$A$ or of $A^*$. It would give an invariant subspace of $A$ of
dimension or codimension one. The spectrum of the transitive operator
$A$ is connected, since otherwise a Riesz spectral projection would
give a non-trivial invariant subspace, and
$\sigma(U)=\{1/\lambda:\lambda\in\sigma(A)\}$. The last assertion
follows from Proposition~\ref{obstruction}.

(\ref{ch:hyper}) The operator $A$ commutes with $U^k$. Hence a
hyperinvariant subspace of $U^k$ is invariant under $A$, and it is
trivial.
\end{proof}

In Lemmas~\ref{coordinates} and~\ref{apery} and in
Theorem~\ref{lattice} no transitivity is assumed. We fix an
invertible operator $U$ on a Hilbert space and a closed subspace $M$
such that
\[
 UM\subseteq M,\qquad UM\ne M .
\]
The subspace $UM$ is closed, and
\[
 \cE=M\ominus UM
\]
is a non-zero closed subspace. The next lemma shows that every vector
of $M$ has a well-defined sequence of ``Taylor coefficients'' in
$\cE$, with respect to which $U$ acts as multiplication by the
variable.

\begin{lemma}\label{coordinates}
For every $j\ge0$ there is a bounded linear map
$\kappa_j\colon M\to\cE$ such that the following hold.
\begin{enumerate}[label=\textup{(\alph*)},ref=\alph*]
\item\label{co:exp} For every $h\in M$ and every $r\ge0$,
\[
 h-\sum_{j=0}^{r}U^j\kappa_jh\in U^{r+1}M .
\]
\item\label{co:shift} $\kappa_0(Uh)=0$ and
$\kappa_j(Uh)=\kappa_{j-1}h$ for all $h\in M$ and $j\ge1$.
\item\label{co:delta} For all $i,j\ge0$ and $e\in\cE$ we have
$\kappa_j(U^ie)=e$ if $i=j$ and $\kappa_j(U^ie)=0$ if $i\ne j$.
\end{enumerate}
Consequently, for every $r\ge0$ the space $M$ is the topological
direct sum
\begin{equation}\label{dec}
 M=\cE\dotplus U\cE\dotplus\cdots\dotplus U^r\cE\dotplus U^{r+1}M ,
\end{equation}
and the projection onto the summand $U^j\cE$ is $U^j\kappa_j$.
\end{lemma}

\begin{proof}
Let $P$ be the orthogonal projection of $M$ onto $\cE$ and set
$V=U^{-1}(I-P)$ on $M$. Then $VU=I$ on $M$, $V\cE=\{0\}$ and
$I=P+UV$. Iteration gives
\[
 I=\sum_{j=0}^r U^jPV^j+U^{r+1}V^{r+1}.
\]
Take $\kappa_j=PV^j$. The identities $PU=0$ and $VU=I$ give
(\ref{co:shift}), and $V\cE=\{0\}$ gives~(\ref{co:delta}). Thus the
terms in the sum are the coordinate projections in~\eqref{dec}.
\end{proof}

The same proof works for any closed complement $\cE$ of $UM$ in
$M$, with $P$ the corresponding bounded projection. For the orthogonal
complement we have the useful bound
$\norm{\kappa_j}\le\norm{U^{-1}}^j$.

We also need an elementary fact about submonoids of $\N_0$. For a
numerical semigroup $\Gamma$, the set $\Gamma\setminus(n+\Gamma)$
is called the Ap\'ery set of $n$.

\begin{lemma}\label{apery}
Let $\Gamma\ne\{0\}$ be an additive submonoid of $\N_0$, let $d$ be
the greatest common divisor of the elements of $\Gamma\setminus\{0\}$,
and let $n\in\Gamma\setminus\{0\}$. Then the set
$\Gamma\setminus(n+\Gamma)$ has exactly $n/d$ elements.
\end{lemma}

\begin{proof}
Let $\pi\colon\Z\to\Z/n\Z$ be the quotient map. The set $\pi(\Gamma)$
contains $0$ and is closed under addition in a finite group, so it is
a subgroup. Hence it is the image of the subgroup of $\Z$ generated by
$\Gamma$, which is $d\Z$. Since $d$ divides $n$, the group
$\pi(\Gamma)=d\Z/n\Z$ has $n/d$ elements. Let $c\in\pi(\Gamma)$, and
let $\gamma_c$ be the least element of $\Gamma$ in the class $c$.
Since $n\in\Gamma$, the elements of $\Gamma$ in the class $c$ are the
numbers $\gamma_c+tn$ with $t\ge0$, and the elements of $n+\Gamma$ in
this class are the numbers $\gamma_c+tn$ with $t\ge1$. Therefore
$\Gamma\setminus(n+\Gamma)=\{\gamma_c:\ c\in\pi(\Gamma)\}$.
\end{proof}

\begin{theorem}\label{lattice}
Let $U$ be an invertible operator on a Hilbert space, and suppose that
there is a closed subspace $M$ such that $UM\subseteq M$ and
$UM\ne M$. Let $\cE=M\ominus UM$.
\begin{enumerate}[label=\textup{(\alph*)},ref=\alph*]
\item\label{la:div} For all positive integers $i$ and $j$, we have
$\Lat U^i\subseteq\Lat U^j$ if and only if $i$ divides $j$.
More generally, for additive submonoids $\Gamma,\Lambda$ of $\N_0$,
\[
 \Gamma\subseteq\Lambda
 \ \Longleftrightarrow\ \cW_\Gamma(U)\subseteq\cW_\Lambda(U)
 \ \Longleftrightarrow\ \Lat\cW_\Lambda(U)\subseteq\Lat\cW_\Gamma(U),
\]
where the lattice of an algebra consists of its common closed invariant
subspaces.
\item\label{la:mon} Let $\Gamma$ be an additive submonoid of $\N_0$,
let $\cD\ne\{0\}$ be a closed subspace of $\cE$, and let
\[
 M_\Gamma=\overline{\operatorname{span}}\,\{U^je:\ j\in\Gamma,\ e\in\cD\}.
\]
Then $\cD\subseteq M_\Gamma\subseteq M$ and
$\Gamma_U(M_\Gamma)=\Gamma$, that is, $U^jM_\Gamma\subseteq M_\Gamma$
for an integer $j$ if and only if $j\in\Gamma$. If $\Gamma\ne\{0\}$
and $d$ is the greatest common divisor of the elements of
$\Gamma\setminus\{0\}$, then for every $n\in\Gamma\setminus\{0\}$ the
space $M_\Gamma$ is the topological direct sum of $U^nM_\Gamma$ and
of the $n/d$ subspaces $U^\gamma\cD$,
$\gamma\in\Gamma\setminus(n+\Gamma)$. In particular
\[
 \dim(M_\Gamma\ominus U^nM_\Gamma)=\frac nd\,\dim\cD .
\]
\item\label{la:gcd} Let $i$ and $j$ be positive integers, with
greatest common divisor $d$. Then $\Lat U^d=\Lat U^i\cap\Lat U^j$ if
and only if $i$ divides $j$ or $j$ divides $i$.
\end{enumerate}
\end{theorem}

\begin{proof}
We begin with~(\ref{la:mon}). Clearly $\cD\subseteq M_\Gamma\subseteq M$
and $U^jM_\Gamma\subseteq M_\Gamma$ for $j\in\Gamma$. If $j\ge0$ and
$j\notin\Gamma$, then $\kappa_j$ vanishes on $M_\Gamma$, whereas
$\kappa_j(U^je)=e$ for $e\in\cD$, by Lemma~\ref{coordinates}.
If $j<0$, the inclusion $U^jM_\Gamma\subseteq M_\Gamma$ would imply
$\cD\subseteq U^{-j}M_\Gamma\subseteq UM$, which is impossible.
Thus $\Gamma_U(M_\Gamma)=\Gamma$.

For $n\in\Gamma\setminus\{0\}$ put $\Gamma_0=\Gamma\setminus(n+\Gamma)$.
By Lemma~\ref{apery} this set has $n/d$ elements. On $M_\Gamma$ the
bounded projection
\[
 P_\Gamma=\sum_{\gamma\in\Gamma_0}U^\gamma\kappa_\gamma
\]
retains precisely the generators $U^je$, $j\in\Gamma_0$, and kills
those with $j\in n+\Gamma$. Its range is isomorphic to
$\cD^{\Gamma_0}$ via the coordinates $\kappa_\gamma$, with inverse
$(e_\gamma)\mapsto\sum_\gamma U^\gamma e_\gamma$. The range of $I-P_\Gamma$
is $U^nM_\Gamma$, by density of the generators and closedness of
$U^nM_\Gamma$. This proves the direct sum and the dimension formula.

(\ref{la:div}) The forward implications are immediate. Conversely,
$M_\Lambda\in\Lat\cW_\Lambda(U)$, and if it belongs to
$\Lat\cW_\Gamma(U)$ then $\Gamma\subseteq\Gamma_U(M_\Lambda)=\Lambda$.
Taking $\Gamma=j\N_0$ and $\Lambda=i\N_0$ proves the divisibility
assertion.

(\ref{la:gcd}) The inclusion
$\Lat U^d\subseteq\Lat U^i\cap\Lat U^j$ always holds. If $i$ divides
$j$, then $d=i$ and $\Lat U^i\cap\Lat U^j=\Lat U^i$
by~(\ref{la:div}). The case where $j$ divides $i$ is symmetric.
Suppose that neither of the two numbers divides the other. Then
$d<\min\{i,j\}$, and $d$ does not belong to the monoid
$\Gamma=i\N_0+j\N_0$, whose non-zero elements are at least
$\min\{i,j\}$. By~(\ref{la:mon}) there is a closed subspace $L$ with
$\Gamma_U(L)=\Gamma$. It belongs to $\Lat U^i\cap\Lat U^j$ but not to
$\Lat U^d$.
\end{proof}

For example, $\Gamma=\{0,2,3,4,\dots\}$ is an additive submonoid of
$\N_0$. Hence, under the hypothesis of Theorem~\ref{lattice}, there
is a closed subspace which is invariant under $U^2$ and $U^3$, and so
under $U^n$ for every $n\ge2$, but not under $U$. For $\Gamma=\N_0$
and $n=1$ the theorem gives an invariant subspace
$M_{\N_0}$ of $U$ such that $M_{\N_0}\ominus UM_{\N_0}$ has the same
dimension as $\cD$. Thus every cardinal number $m$ with
$1\le m\le\dim(M\ominus UM)$ is the dimension of $L\ominus UL$ for
some $L\in\Lat U$.

\begin{corollary}\label{allmonoids}
Let $A$ be an invertible operator on a separable infinite-dimensional
Hilbert space such that $A^k$ is transitive for every $k\ge1$ and
$U=A^{-1}$ is intransitive. Then the sets $\Gamma_U(L)$, where $L$
runs over the non-trivial closed subspaces, are exactly the additive
submonoids of $\N_0$. For any such $L$ with
$\Gamma=\Gamma_U(L)\ne\{0\}$, put $d=\gcd(\Gamma\setminus\{0\})$.
There is a unique cardinal $m$, $1\le m\le\aleph_0$, such that
\[
 \dim(L\ominus U^nL)=(n/d)m\qquad(n\in\Gamma\setminus\{0\}).
\]
\end{corollary}

\begin{proof}
Let $L$ be a non-trivial closed subspace. If $j<0$ belonged to
$\Gamma_U(L)$, then $L$ would be invariant under $A^{-j}$, which is
transitive. Hence $\Gamma_U(L)$ is a submonoid of $\Z$ which is
contained in $\N_0$. Conversely, every additive submonoid of $\N_0$ is
of this form by Theorem~\ref{lattice}(\ref{la:mon}), applied to a
non-trivial closed invariant subspace $M$ of $U$. Here $UM\ne M$ by
Proposition~\ref{chains}.

Write $\mu_n=\dim(L\ominus U^nL)$ for $n\in\Gamma$. For $n>0$ we have
$\mu_n>0$, since $-n\notin\Gamma$. The chain
$U^{n+k}L\subseteq U^nL\subseteq L$ gives $\mu_{n+k}=\mu_n+\mu_k$,
as $U^n$ induces an isomorphism of $L/U^kL$ onto
$U^nL/U^{n+k}L$. Hence $k\mu_n=\mu_{kn}=n\mu_k$ for positive
$n,k\in\Gamma$.
If one of these dimensions is infinite, all are $\aleph_0$. Otherwise
$\mu_n=cn$ with a fixed $c>0$. Since $d$ is an integral linear combination
of finitely many elements of $\Gamma$, $m=cd$ is a positive integer.
In both cases $m$ is unique.
\end{proof}

If only $A$ itself is assumed to be transitive, the preceding argument
allows other possibilities. A submonoid of $\Z$ which contains a positive and a
negative integer is a subgroup. Hence, for a non-trivial closed
subspace $L$, the set $\Gamma_U(L)$ is either a submonoid of $\N_0$,
or a submonoid of $-\N_0$ which does not contain $-1$, or a subgroup
$g\Z$ with $g\ge2$. Theorem~\ref{lattice} shows that all the sets of
the first kind occur.

The proofs of Lemma~\ref{coordinates}, of Theorem~\ref{lattice} and
of Corollary~\ref{allmonoids} do not use the complex scalars. These
results remain valid, with the same proofs, for operators on real
Hilbert spaces. We shall use this in Section~\ref{realsec}.

In the situation of Proposition~\ref{chains} the Taylor coefficients
of Lemma~\ref{coordinates} determine the vector.

\begin{proposition}\label{series}
Let $A$, $U$ and $M$ be as in Proposition~\textup{\ref{chains}}, and
let $\cE=M\ominus UM$. The linear map $h\mapsto(\kappa_jh)_{j\ge0}$
from $M$ into the space of the sequences in $\cE$ is injective, each
of its coordinates is continuous, and it carries $U$ to the forward
shift $(e_0,e_1,\dots)\mapsto(0,e_0,e_1,\dots)$. In particular
$U|_M$ is unitarily equivalent to multiplication by the variable on a
Hilbert space of $\cE$-valued holomorphic functions on
$|z|<1/\norm{U^{-1}}$ with continuous point evaluations.
\end{proposition}

\begin{proof}
The assertion about $U$ is
Lemma~\ref{coordinates}(\ref{co:shift}). If $\kappa_jh=0$ for all
$j\ge0$, then $h\in U^{r+1}M$ for every $r\ge0$ by
Lemma~\ref{coordinates}(\ref{co:exp}), and $h=0$ by
Proposition~\ref{chains}(\ref{ch:limits}). Since
$\norm{\kappa_j}\le\norm{U^{-1}}^j$, the series
$\sum_j(\kappa_j h)z^j$ converges locally uniformly on this disc,
uniformly for $\norm h\le1$. Give the image the norm transported
from $M$.
\end{proof}

\subsection{Multiplication on the Laurent polynomials}
We now reformulate the inverse problem in the spirit of
\cite[Theorem~A]{BO}. Let $\cL=\C[z,z^{-1}]$ be the space of the
Laurent polynomials.

\begin{proposition}\label{laurent}
The following assertions are equivalent.
\begin{enumerate}[label=\textup{(\alph*)},ref=\alph*]
\item\label{la:op} The inverse problem has a negative answer. That is,
there is an invertible operator $A$ on a separable infinite-dimensional
complex Hilbert space such that $A$ has a non-trivial closed invariant
subspace and $A^{-1}$ has none.
\item\label{la:model} There is an inner product on $\cL$ such that
multiplication by $z$ and multiplication by $z^{-1}$ extend to bounded
operators $Z$ and $Z^{-1}$ on the completion of $\cL$, the operator
$Z^{-1}$ has no non-trivial closed invariant subspace, and $\cP$ is not
dense in the completion.
\end{enumerate}
\end{proposition}

\begin{proof}
Suppose that~(\ref{la:model}) holds. The operators $Z$ and $Z^{-1}$ are
inverse to each other on the dense subspace $\cL$, hence on the
completion, which is infinite-dimensional and separable. The closure
of $\cP$ is invariant under $Z$ and contains the non-zero vector $1$.
By hypothesis this closure is a proper subspace. So $A=Z$ has the properties
in~(\ref{la:op}).

Conversely, let $A$ be as in~(\ref{la:op}), acting on $K$, let $M$ be a
non-trivial closed invariant subspace of $A$, and let $e\in M$ be a
non-zero vector. Consider the linear map $\Phi:\cL\to K$ given by
$\Phi(F)=F(A)e$. Its range contains the vectors $p(A^{-1})e$,
$p\in\cP$, so it is dense, because $e$ is cyclic for $A^{-1}$. Suppose
that $F(A)e=0$ for some non-zero $F\in\cL$, and write
$F(z)=z^ip(z^{-1})$ with an integer $i$ and a non-zero polynomial $p$.
Then $p(A^{-1})e=0$. Since $e\ne0$, the degree of $p$ is at least one,
and the linear span of the vectors $A^{-j}e$, $0\le j<\deg p$, is a
non-zero finite-dimensional subspace which is invariant under
$A^{-1}$. This is impossible. Hence $\Phi$ is
injective, and $\ip FG=\ip{F(A)e}{G(A)e}$ is an inner product on
$\cL$. The map $\Phi$ extends to a unitary operator from the completion
of $\cL$ onto $K$, which carries multiplication by $z$ and by $z^{-1}$
to $A$ and to $A^{-1}$. The closure of $\cP$ is carried to the closed
linear span of the vectors $A^je$, $j\ge0$, which is contained in $M$.
Hence $\cP$ is not dense.
\end{proof}

By symmetry one can exchange the roles of $z$ and $z^{-1}$
in~(\ref{la:model}). The construction in~\cite[Theorem~A]{BO} provides an inner product on
$\cP$ for which multiplication by $z$ is transitive. The inverse
problem asks for an inner product on the larger space $\cL$ with the
same property, for which multiplication by $z$ is moreover invertible
and the polynomials in $z^{-1}$ are not dense. By
Proposition~\ref{obstruction} the spectrum of the operator $Z$
in~(\ref{la:model}) must separate $0$ from infinity.

In the Laurent model the closure $M=\overline{\cP}$ of the
polynomials is invariant under $Z$, and we may choose the constants as
a complement of $ZM$ in $M$. The Taylor coefficients of
Lemma~\ref{coordinates} are then scalars. They are the Taylor
coefficients of holomorphic functions on the whole component of the
resolvent set which contains zero.

\begin{proposition}\label{powerseries}
Suppose that the inner product on $\cL$ has the properties of
Proposition~\textup{\ref{laurent}(\ref{la:model})}. Let $M$ be the
closure of $\cP$, and let $\Omega$ be the component of
$\C\setminus\sigma(Z)$ containing $0$. The identity on $\cP$ extends
to a continuous injection $h\mapsto\wh h$ of $M$ into the holomorphic
functions on $\Omega$ with the topology of locally uniform convergence.
Moreover $\wh{Zh}(\lambda)=\lambda\wh h(\lambda)$. In particular
each coefficient functional $p\mapsto\co j(p)$ is continuous on $\cP$
and the extended coefficients determine every $h\in M$.
\end{proposition}

\begin{proof}
For $\lambda\in\Omega$ the subspace $(Z-\lambda I)M$ is closed and
proper in $M$. Indeed, equality would imply that $(Z-\lambda I)^{-1}$
leaves $M$ invariant. By the Neumann series the same would hold in a
neighbourhood of $\lambda$, and hence throughout $\Omega$ by applying
the identity theorem to the resolvent on $M$ followed by the quotient
map modulo $M$. This is impossible at zero since $Z^{-1}$ is transitive.

Division of polynomials by $z-\lambda$ and density now give
$M=\C1\dotplus(Z-\lambda I)M$, since the sum is closed. Thus
\[
 \C\oplus M\longrightarrow M,\qquad
 (c,g)\longmapsto c\,1+(Z-\lambda I)g
\]
is a bounded bijection. Its inverse depends holomorphically on
$\lambda$. The first coordinate of this inverse, applied to $h$,
defines $\wh h(\lambda)$. It gives the usual evaluation on polynomials
and is locally bounded in operator norm. The identity for $Zh$ follows
by density.

If $\wh h=0$, then $\wh h(0)=0$, so $h=Zg$ with $g\in M$.
Hence $\wh g=0$ by holomorphy. Iterating, we get
$h\in\bigcap_{n\ge0}Z^nM=\{0\}$ by Proposition~\ref{chains}.
The assertions about the coefficients follow from Cauchy's formula
and the identity theorem.
\end{proof}

For $Z$ unitarily equivalent to $A^{-1}$ in Theorem~\ref{thm:inverse},
$\Omega$ is the whole unit disc. The polynomials in $z^{-1}$ are
dense in the completion of $\cL$, by transitivity of $Z^{-1}$.

\begin{remark}\label{cowendouglas}
Let $S$ be the restriction of $Z$ to $M$. The proof of
Proposition~\ref{powerseries} shows that, for every
$\lambda\in\Omega$, the operator $S-\lambda I$ is bounded below and
its range $(Z-\lambda I)M$ is the kernel of the functional
$h\mapsto\wh h(\lambda)$, which has codimension one in $M$. Hence
$S^*-\overline\lambda I$ is surjective, and its kernel is spanned by
the vector $k_\lambda\in M$ with $\wh h(\lambda)=\ip h{k_\lambda}$.
The vectors $k_\lambda$, $\lambda\in\Omega$, span a dense subspace of
$M$, because the map $h\mapsto\wh h$ is injective. Thus $S^*$ belongs
to the class $B_1(\Omega^\#)$ of Cowen and Douglas~\cite{CD}, where
$\Omega^\#=\{\overline\lambda:\lambda\in\Omega\}$; compare~\cite{JFJ}.
For the operator of Theorem~\ref{thm:inverse}, $\Omega^\#$ is the unit disc.
\end{remark}

\section{The multiplication operator}\label{model}

We recall the part of the construction of~\cite{BO} which we shall
use. The two distinguished blocks at each level will be used to keep,
up to a small error, the action of an operator on a given
finite-dimensional subspace.
The other blocks will be used to introduce approximate eigenvalues.

\subsection{The space and its orthonormal bases}
Let $d_0=1$ and, for $n\ge1$,
\begin{equation}\label{recursion}
 a_n=(2d_{n-1})^{d_{n-1}},\qquad m_n=a_n^{4d_{n-1}},\qquad
 d_n=2m_nd_{n-1}.
\end{equation}
The first values are $a_1=2$, $m_1=16$ and $d_1=32$, and the integers
$d_n$ grow very rapidly. For instance $a_2=2^{192}$ and
$d_2=2^{24582}$.

For $n\ge1$ we define a monomial $w_n$ and a binomial $b_n$ by
\begin{equation}\label{wb}
 w_n(z)=m_nz^{d_{n-1}},\qquad b_n(z)=1-2w_n(z)^{m_n}.
\end{equation}
Next we define, for every $n\ge1$, a family of $2m_n$ polynomials
$F_{n,j,\delta}$, where $0\le j<m_n$ and $\delta\in\{0,1\}$. For
$j=0$ we put $F_{n,0,0}=1$ and $F_{n,0,1}=b_n$, and for $1\le j<m_n$
\begin{equation}\label{factors}
 F_{n,j,\delta}(z)=w_n(z)^jb_n(z)^{\delta}
 +\Bigl(1-\frac j{m_n}\Bigr)a_nz\,w_n(z)^{j-1}b_n(z)^{1-\delta}.
\end{equation}
Each of these polynomials has at most three non-zero coefficients,
and its degree is less than $d_n$. We call them the \emph{factors} at
the \emph{level} $n$. Finally let $\cB_0=\{1\}$ and, for $n\ge1$,
\begin{equation}\label{basis}
 \cB_n=\Bigl\{\prod_{s=1}^nF_{s,j_s,\delta_s}:\ 0\le j_s<m_s,\
 \delta_s\in\{0,1\}\Bigr\},\qquad \cB=\bigcup_{n\ge0}\cB_n .
\end{equation}

By~\cite[Section~2]{BO}, $\cB_n$ is a basis of the space $H_n$ of
the polynomials of degree less than $d_n$, and $\cB$ is a basis of
$\cP$. We define the inner product on $\cP$ by requiring $\cB$ to
be orthonormal. Let $H$ be the completion of $\cP$ and let $P_n$ be
the orthogonal projection onto $H_n$. Multiplication by $z$ on $\cP$
extends to a quasinilpotent operator $T$ on $H$ with $\norm T<1$.
Indeed, $\bigl|\norm T-8/113\bigr|\le2^{-149}$ by~\cite[Lemma~2.12]{BO}.
By~\cite[Theorem~5.3 and Corollary~6.4]{BO}, $T^3$ is transitive and
\begin{equation}\label{algebras}
 \{T^3\}'=\{T\}'=\cW(T).
\end{equation}
Moreover every non-zero operator which commutes with $T$ is
injective~\cite[Theorem~5.3]{BO}.

The polynomials in $\cB$ have real coefficients. Hence the map which
conjugates the coefficients of a polynomial extends to an antilinear
isometric involution $x\mapsto\overline x$ of $H$, and
$\ip{\overline x}{\overline y}=\overline{\ip xy}$. The real Hilbert
space
\[
 H_\R=\{x\in H:\ \overline x=x\}
\]
is the closure of the polynomials with real coefficients, and
$H=H_\R\oplus iH_\R$. We say that an operator $S$ on $H$ is
\emph{real} if $S\overline x=\overline{Sx}$ for all $x\in H$, that
is, if $SH_\R\subseteq H_\R$. The adjoint and the inverse of a real
operator are real, a strong limit of real operators is real, and
$p(T)$ is real if the polynomial $p$ has real coefficients.

\subsection{The matrices at a finite level}
At the level $n\ge1$ we use the abbreviations
\begin{equation}\label{abbrev}
 d=d_{n-1},\quad a=a_n,\quad m=m_n,\quad D=2m,\quad q=d_n=Dd,
 \qquad C_s=(2s)^{s/64}.
\end{equation}
We write $\bM_s$ for the algebra of complex $s$ by $s$ matrices,
and $N_s$ for the shift $N_se_i=e_{i+1}$ for $0\le i<s-1$,
$N_se_{s-1}=0$. Put
\[
 g_j=\frac{F_{n,j,0}+F_{n,j,1}}{\sqrt2},\qquad
 g_{m+j}=\frac{F_{n,j,0}-F_{n,j,1}}{\sqrt2}\qquad(0\le j<m).
\]
We now pass to coordinates. We identify $\C^q$ with the orthogonal
sum of $D$ copies of $\C^d$. For $v\in\C^q$ we write
$v_0,\dots,v_{D-1}\in\C^d$ for its \emph{blocks}, and for $u\in\C^d$
we write $[u]_j$ for the vector of $\C^q$ whose $j$th block is $u$ and
whose other blocks are zero. We write $Q_j$ for the orthogonal
projection $v\mapsto[v_j]_j$ onto the $j$th block. For $B\in\bM_d$
the matrix $I_D\otimes B$ acts as $B$ on each block. Let
$V_0:\C\to H_0$ send a scalar to the corresponding constant
polynomial, and define $V_n:\C^{d_n}\to H_n$ and
$J_n:\C^{d_{n-1}}\to\C^{d_n}$ by
\begin{equation}\label{VJ}
 V_nv=\sum_{j=0}^{D-1}g_j\,V_{n-1}v_j,\qquad
 J_nu=\frac{[u]_0+[u]_m}{\sqrt2}.
\end{equation}

By~\cite[Lemma~2.4]{BO}, $V_n$ is unitary and $J_n$ is an isometry. Since
$(g_0+g_m)/\sqrt2=1$, we have
\[
 V_nJ_n=V_{n-1},\qquad (I_D\otimes B)J_n=J_nB\quad(B\in\bM_d).
\]
Let $L_n$ take the orthonormal coordinates given by $V_n$ to the
monomial coefficients, so that $(V_nv)(z)=\sum_i(L_nv)_iz^i$. Thus
$L_n$ is the matrix denoted by $A_n$ in~\cite{BO}. The matrix of
multiplication by $z$ modulo $z^{d_n}$ in the orthonormal coordinates
is $T_n=L_n^{-1}N_{d_n}L_n$. In particular $T_n^{d_n}=0$.

For each $B\in\bM_{d_n}$ there is a unique operator $\io_n(B)$ on $H$
such that
\[
 \io_n(B)V_N=V_N(I_{d_N/d_n}\otimes B)\qquad(N\ge n).
\]
The map $\io_n$ is an isometric unital $*$-homomorphism and every
$H_N$ with $N\ge n$ reduces $\io_n(B)$, by~\cite[Lemma~2.10]{BO}.
Write $\hT_n=\io_n(T_n)$. By~\cite[Propositions~2.8 and~2.11]{BO}
the $T_n$ are contractions, and
\begin{equation}\label{global}
 \norm{T-\hT_n}\le2C_{d_n}^{-50},\qquad
 \norm{T_N-I_{d_N/d_n}\otimes T_n}\le2C_{d_n}^{-50}\quad(N\ge n\ge1).
\end{equation}
Let $n\ge3$ and let $p$ be a polynomial of degree less than $q=d_n$.
We shall use the estimates
\begin{equation}\label{transfer}
\begin{aligned}
 \norm{p(T)-\io_n(p(T_n))}&\le C_q^{-40}\norm{p(T_n)},\\
 \norm{p(T_N)-I_{d_N/d_n}\otimes p(T_n)}&\le C_q^{-40}\norm{p(T_n)}
 \qquad(N\ge n).
\end{aligned}
\end{equation}
Indeed $\norm{L_n},\norm{L_n^{-1}}\le C_q$ by~\cite[Proposition~2.8]{BO}.
The vector of coefficients of $p$ is $p(N_q)e_0$, of norm at most
$C_q^2\norm{p(T_n)}$. By Cauchy--Schwarz,
$\sum_i i\,|\co i(p)|\le q^{3/2}C_q^2\norm{p(T_n)}$, where $\co i(p)$
denotes the coefficient of $z^i$. Since
$\norm{B^i-B'^i}\le i\norm{B-B'}$ for contractions $B,B'$, the two
estimates follow from~\eqref{global} and $2q^{3/2}\le C_q^8$.

\subsection{The two distinguished blocks at odd levels}
Put $y_n(z)=(m/a)z^d$ and
\[
 X_n=I_D\otimes T_{n-1},\qquad\Sigma_n=Q_m-Q_0 .
\]
By~\cite[Proposition~2.8, (2.28)]{BO},
\begin{equation}\label{finite}
 \norm{T_n-X_n}\le C_d^{-50},\qquad
 \norm{y_n(T_n)-X_n\Sigma_n}\le C_d^{-50}\qquad(n\ge2).
\end{equation}
The matrix $X_n\Sigma_n$ acts as $-T_{n-1}$ on the block $0$ and as
$T_{n-1}$ on the block $m$, and it vanishes on the other blocks. The
two signs are different. For this reason we shall use the second
approximation only through its square. The point of squaring is that
$\Sigma_n^2=Q_0+Q_m$ is the projection onto the two distinguished
blocks and $X_n$ commutes with $\Sigma_n$.

We also record a consequence for the powers of $T$:
\begin{equation}\label{smallpower}
 \norm{T^d}\le a/m=a^{1-4d}\qquad\text{for all sufficiently large }n.
\end{equation}
Indeed, $\norm{X_n\Sigma_n}=\norm{T_{n-1}}=\norm{\hT_{n-1}}$. For
$n\ge3$ we apply~\eqref{transfer} to $y_n$, whose degree is $d<q$, and
then use~\eqref{finite} and~\eqref{global}:
\[
 \bigl|\norm{y_n(T)}-\norm T\bigr|
 \le C_q^{-40}\norm{y_n(T_n)}+C_d^{-50}+2C_d^{-50}
 \le2C_q^{-40}+3C_d^{-50}.
\]
Thus $\norm{y_n(T)}\to\norm T<1$ as $n\to\infty$, and
$y_n(T)=(m/a)T^d$. This proves~\eqref{smallpower}. The convergence of
the norms is also part of~\cite[Lemma~6.1(d)]{BO}.

By induction in~\eqref{recursion}, $m_n\equiv1$ and
$d_n\equiv(-1)^n$ modulo $3$. Indeed, if $3$ does not divide $d_{n-1}$,
then $m_n$ is the square of an integer which is not divisible by $3$,
and $d_n=2m_nd_{n-1}\equiv-d_{n-1}$. Thus $3$ divides $d-1$ when $n$
is odd.
Let $t\ge4$ be even, $r\ge1$, $N=t+2r-1$ and
$\mathcal J=\{t+1,t+3,\ldots,N\}$. In the identification
\[
 \C^{d_N}=\C^{2m_N}\otimes\cdots\otimes\C^{2m_{t+1}}\otimes\C^{d_t}
\]
let $Q_*$ be the tensor product of the projections onto
$\operatorname{span}\{e_0,e_{m_n}\}$ in the factors indexed by
$n\in\mathcal J$ and the identity in every other factor.
For $J_{t,N}=J_N\cdots J_{t+1}$, formula~\eqref{VJ} gives
\begin{equation}\label{Jstar}
 V_NJ_{t,N}=V_t,\qquad Q_*J_{t,N}=J_{t,N},\qquad
 (I_{d_N/d_t}\otimes B)J_{t,N}=J_{t,N}B\quad(B\in\bM_{d_t}).
\end{equation}

The next lemma lifts a polynomial in $T_t$ to the level $N$. Up to a small error, the lifted polynomial acts as before on the
range of $Q_*$ and vanishes on the orthogonal complement, and it is
again a polynomial in $z^3$.

\begin{lemma}\label{two}
Let $h\in z^3\C[z^3]$ have degree less than $d_t$. There is a
polynomial $h_N\in z^6\C[z^3]$ of degree less than $d_N$ such that
\begin{equation}\label{lift}
 \norm{h_N(T_N)-Q_*(I_{d_N/d_t}\otimes h(T_t))}
 \le \left(\prod_{s=t}^{N-1}(1+C_{d_s}^{-40})-1\right)\norm{h(T_t)}.
\end{equation}
The factor in parentheses tends to zero as $t\to\infty$, uniformly in $r$.
\end{lemma}

\begin{proof}
Put $h_t=h$ and, for $t<n\le N$, let
\[
 h_n(z)=
 \begin{cases}
 y_n(z)^2\,z^{-2}h_{n-1}(z)=(m/a)^2z^{2(d-1)}h_{n-1}(z),&n\text{ odd},\\
 h_{n-1}(z),&n\text{ even}.
 \end{cases}
\]
Here $d,a,m$ are taken at level $n$. For odd $n$ the exponent
$2(d-1)$ is divisible by $3$, by the congruence above. Hence every
$h_n$ belongs to $z^3\C[z^3]$, and $h_N\in z^6\C[z^3]$ because the
level $t+1$ is odd. Moreover $\deg h_n<3d\le d_n$ by induction.

Let $S_n=\Sigma_n^2$ at odd levels and $S_n=I$ at even levels. We claim
that, for $t<n\le N$,
\begin{equation}\label{liftstep}
 \norm{h_n(T_n)-S_n h_{n-1}(X_n)}
 \le C_d^{-40}\norm{h_{n-1}(T_{n-1})}.
\end{equation}
For even $n$ this is the second estimate in~\eqref{transfer}, applied
at the level $n-1\ge3$. Let $n$ be odd and put $f=h_{n-1}/z^2$, which
is a polynomial. Since $X_n$ commutes with $\Sigma_n$, the two
matrices on the left of~\eqref{liftstep} are
\[
 h_n(T_n)=y_n(T_n)^2 f(T_n),\qquad
 S_nh_{n-1}(X_n)=(X_n\Sigma_n)^2 f(X_n).
\]
The coefficient vector of $f$ has the same norm as that of $h_{n-1}$,
which is at most $C_d^2\norm{h_{n-1}(T_{n-1})}$, as in the proof
of~\eqref{transfer}. By the Cauchy--Schwarz inequality and the first
estimate in~\eqref{finite},
\[
 \norm{f(T_n)}\le\sqrt d\,C_d^2\norm{h_{n-1}(T_{n-1})},\qquad
 \norm{f(T_n)-f(X_n)}\le d^{3/2}C_d^{-48}\norm{h_{n-1}(T_{n-1})}.
\]
By the second estimate in~\eqref{finite} we have
$\norm{y_n(T_n)}\le2$ and
$\norm{y_n(T_n)^2-(X_n\Sigma_n)^2}\le3C_d^{-50}$. Hence the left hand
side of~\eqref{liftstep} is at most
\[
 (3\sqrt d+d^{3/2})C_d^{-48}\norm{h_{n-1}(T_{n-1})}
 \le C_d^{-40}\norm{h_{n-1}(T_{n-1})}.
\]
This proves the claim.

Now $h_{n-1}(X_n)=I_D\otimes h_{n-1}(T_{n-1})$. The maps
$B\mapsto S_n(I_D\otimes B)$ are contractions whose composition sends
$B\in\bM_{d_t}$ to $Q_*(I_{d_N/d_t}\otimes B)$. Iterating
\eqref{liftstep} gives~\eqref{lift}, since at each step the norm of
$h_n(T_n)$ increases by a factor of at most $1+C_d^{-40}$. The uniform
assertion follows from $\sum_s C_{d_s}^{-40}<\infty$.
\end{proof}

\section{Approximate eigenvectors at a finite level}\label{discsec}

We next construct polynomials in the matrices $T_N$ which have
approximate eigenvectors at prescribed points of the unit disc, for
the matrix and its adjoint simultaneously. We first make a polynomial
act on the index of the blocks at one level. We then add the matrices
obtained at several odd levels.

\subsection{A polynomial which acts on the block index}
Fix an odd $n\ge5$ and use~\eqref{abbrev}. We recall the factorisation
of~\cite[Lemma~2.5 and Proposition~2.6]{BO}. Let
\[
 E=e_0e_{d-1}^*,\qquad Z=I_D\otimes N_d+\tfrac1m N_D\otimes E,
 \qquad Y=mZ^d=N_D\otimes I_d .
\]
Let $\alpha_j=1-j/m$ for $1\le j<m$ and define $R\in\bM_D$ by
\begin{equation}\label{R}
\begin{gathered}
 Re_0=0,\qquad Re_j=r_je_{j-1}\quad(1\le j<D),\\
 r_j=\alpha_j,\qquad r_m=0,\qquad r_{m+j}=-\alpha_j\qquad(1\le j<m).
\end{gathered}
\end{equation}
With $\wt R=R\otimes I_d$, $\tP=I_q+aZ\wt R$ and
$U=I_D\otimes L_{n-1}$ we have
\begin{equation}\label{TnY}
 T_n=U^{-1}\tP^{-1}Z\,\tP\,U.
\end{equation}
We average only over multiples of three, so that the polynomial
$\varpi_n$ defined below is a polynomial in $z^3$. Let
\[
 \ell=\ell_n=\lfloor m^{2/3}/3\rfloor,\qquad
 \mathcal I=3\Z\cap[D-3\ell,D),\qquad
 \vartheta_i(z)=\frac1\ell\sum_{j\in\mathcal I}z^{j-i}\quad (0\le i<d).
\]
Thus $\mathcal I$ has $\ell$ elements. Put $\Theta_i=\vartheta_i(Y)$ and
$\Pi_n=\Theta_0$. Since $Y$ moves each block one place to the right,
$\Pi_n=\vartheta_0(N_D)\otimes I_d$ maps the first $3\ell$ blocks into
the last $3\ell$ blocks and vanishes on the other blocks. Clearly
$\norm{\Pi_n}\le1$. With $Q=Q_0+Q_m$ we have
\begin{equation}\label{PiQ}
 Q\,\Pi_n=0,\qquad\norm{\Pi_nQ}=\ell^{-1/2},\qquad
 \norm{\Pi_n}\ge\frac12 .
\end{equation}
Indeed $\Pi_n$ vanishes on block $m$ and sends $[\xi]_0$ to
$\ell^{-1}\sum_{j\in\mathcal I}[\xi]_j$. For a unit vector $\xi\in\C^d$,
\[
 \ip{\Pi_n\Bigl(\ell^{-1/2}\sum_{h=0}^{\ell-1}[\xi]_{3h}\Bigr)}
    {\ell^{-1/2}\sum_{j\in\mathcal I}[\xi]_j}
 =\ell^{-2}\sum_{h=0}^{\ell-1}(\ell-h)=\frac{\ell+1}{2\ell}.
\]
We shall need unit vectors on which $\Pi_n$ attains its norm and which
are orthogonal to the blocks $0$ and $m$. To find them we use the
residues modulo three once more. The matrix $\vartheta_0(N_D)$ is a
polynomial in $N_D^3$. For $\rho\in\{0,1,2\}$ let
$\mathfrak E_\rho\subseteq\C^D$ be the span of the basis vectors $e_i$
with $i\equiv\rho$ modulo $3$. These three subspaces reduce $N_D^3$,
hence $\vartheta_0(N_D)$. Since $m\equiv1$, we have $D=2m=3s+2$ with
an integer $s$. Thus $\mathfrak E_0$ and $\mathfrak E_1$ have
dimension $s+1$ and $\mathfrak E_2$ has dimension $s$, and in the
bases $(e_{3i+\rho})_i$ the matrix $N_D^3$ acts as $N_{s+1}$,
$N_{s+1}$ and $N_s$, respectively. The shift $N_s$ is the compression
of $N_{s+1}$ to a subspace which is invariant under $N_{s+1}^*$.
Hence the restriction of $\vartheta_0(N_D)$ to $\mathfrak E_2$ is a
compression of its restriction to $\mathfrak E_1$, and
\begin{equation}\label{residue}
 \bigl\lVert\vartheta_0(N_D)|_{\mathfrak E_1}\bigr\rVert
 =\norm{\vartheta_0(N_D)}=\norm{\Pi_n}.
\end{equation}
Consider the polynomial
\begin{equation}\label{varpin}
 \varpi_n(z)=\sum_{i=0}^{d-1}(-a)^i\,z^i\,\vartheta_i(mz^d).
\end{equation}
Each exponent $i+d(j-i)=dj-(d-1)i$ is divisible by $3$, since
$d\equiv1$ and $j\equiv0$ modulo $3$. It is at least $6$ and less
than $q=Dd$. Thus $\varpi_n\in z^6\C[z^3]$.

\begin{lemma}\label{carrylem}
For every odd $n\ge5$,
$\norm{\varpi_n(T_n)-\Pi_n}\le a_n^{-d_{n-1}/5}$.
\end{lemma}

\begin{proof}
Let $\Xi=\sum_{i<d}(-a)^i Z^i\Theta_i$. Since $Y=mZ^d$, the matrices
$\Theta_i$ commute with $Z$. Multiplication by $\tP=I+aZ\wt R$ gives
\[
 \Xi\tP=\Pi_n+\sum_{i=1}^{d-1}(-a)^i Z^i
 (\Theta_i-\Theta_{i-1}\wt R)-(-a)^dZ^d\Theta_{d-1}\wt R .
\]
For $j\ge1$ we have
\[
 (\Theta_i-\Theta_{i-1}\wt R)[\xi]_j=(1-r_j)\Theta_i[\xi]_j .
\]
This is zero for $j\ge3\ell+i$, and $1-r_j=j/m$ for the remaining
$j\ge1$. On block zero the difference has norm $\ell^{-1/2}$.
Hence, with $\eta=(3\ell+2d)/m$,
$\norm{\Theta_i-\Theta_{i-1}\wt R}\le\ell^{-1/2}+\eta$.
Also $\norm{\wt R\Pi_n}\le\eta$ and $\norm{Z^d}=1/m$. It follows that
\[
 F=\Xi\tP-\tP\Pi_n,\qquad
 \norm F\le a^d(\ell^{-1/2}+\eta+1/m)+a\eta .
\]
The range of $F$ lies in the last $3\ell+d$ blocks, since $Z$ never
decreases the block index.

It suffices to bound $\tP^{-1}$ on these blocks. Put $W=Z\wt R$.
On a basis vector $[e_i]_j$ with $j\ge1$, $W$ acts by
\[
 W[e_i]_j=
 \begin{cases}
 r_j[e_{i+1}]_{j-1},&i<d-1,\\
 (r_j/m)[e_0]_j,&i=d-1.
 \end{cases}
\]
It vanishes on block zero. Distinct non-zero images are orthogonal,
and every non-zero product of $d$ successive weights contains one
factor $1/m$. Thus $\norm{W^d}\le1/m$. Starting in the last
$3\ell+d$ blocks, the first $d$ weights have modulus at most $\eta$
by~\eqref{R}. These blocks need not be invariant under $W$. We apply
first the sum $\sum_{i<d}(-aW)^i$, whose restriction to the span of
these blocks has norm at most $(1-a\eta)^{-1}$, and then
$(I-(-aW)^d)^{-1}$, whose norm is at most $(1-a^d/m)^{-1}$. Hence the
restriction of $\tP^{-1}$ to this subspace satisfies
\[
 \bigl\lVert(I-(-aW)^d)^{-1}\sum_{i=0}^{d-1}(-aW)^i\bigr\rVert
 \le(1-a^d/m)^{-1}(1-a\eta)^{-1}\le3 .
\]
Now $U$ commutes with $\Pi_n$, and
$\norm U,\norm{U^{-1}}\le a$ by~\cite[Proposition~2.8]{BO}.
By~\eqref{TnY},
\[
 \norm{\varpi_n(T_n)-\Pi_n}=\norm{U^{-1}\tP^{-1}FU}
 \le3a^2\norm F\le20a^{2-d/3}\le a^{-d/5},
\]
where we used $\ell^{-1/2},\eta\le2a^{-4d/3}$ and $d\ge32$.
\end{proof}

Let $N\ge n$ with $n$ odd and $n\ge5$. By Lemma~\ref{carrylem},
$\norm{\varpi_n(T_n)}\le2$.
Applying~\eqref{transfer} to $\varpi_n$ we get
\begin{equation}\label{carryN}
 \bigl\lVert\varpi_n(T_N)-I_{d_N/d_n}\otimes\Pi_n\bigr\rVert
 \le a_n^{-d_{n-1}/5}+2C_{d_n}^{-40}.
\end{equation}

\subsection{Adding a group of levels}
Let $t,r,N,\mathcal J$ and $Q_*$ be as in Section~\ref{model}. Grouping
the remaining factors into a space $\mathcal K_0$, we can write
$\C^{d_N}=(\bigotimes_{n\in\mathcal J}\C^{2m_n})\otimes\mathcal K_0$
up to a permutation of factors. For $n\in\mathcal J$ put
\[
 \varsigma_n=\norm{\Pi_n},\qquad
 \Pi_n'=\frac1{\varsigma_n}\,\vartheta_0(N_{2m_n})\in\bM_{2m_n},
\]
so that $\Pi_n'$ has norm one, and let $\wh\Pi_n\in\bM_{d_N}$ be the
matrix which acts as $\Pi_n'$ on the factor $\C^{2m_n}$ and as the
identity on the other factors. Thus
$\wh\Pi_n=I_{d_N/d_n}\otimes\Pi_n/\varsigma_n$ in the original
order of the factors. Let
\begin{equation}\label{Done}
 D_1=\frac{2}{r+1}\sum_{n\in\mathcal J}\wh\Pi_n .
\end{equation}

\begin{lemma}\label{average}
\begin{enumerate}[label=\textup{(\alph*)},ref=\alph*]
\item\label{av:norm} $\norm{D_1}\le1$.
\item\label{av:Q} $Q_*D_1=0$ and
$\norm{D_1Q_*}\le4\max_{n\in\mathcal J}\ell_n^{-1/2}$.
\item\label{av:eig} For every $\lambda\in\overline{\mathbb D}$ there
is a unit vector $\xi\in\C^{d_N}$ such that
\[
 \norm{(D_1-\lambda I)\xi}_2\le\frac3{\sqrt r},\qquad
 \norm{(D_1^*-\overline\lambda I)\xi}_2\le\frac3{\sqrt r},\qquad
 Q_*\xi=0,\qquad Q_*D_1^*\xi=0 .
\]
\end{enumerate}
\end{lemma}

\begin{proof}
(\ref{av:norm}) Let $E_n$ be the span of the first $3\ell_n$ basis
vectors of $\C^{2m_n}$ and let $P_n'$ denote the projection onto
$E_n$ in this factor, tensored with the identity on the other factors.
Put $S_n=\wh\Pi_n$ and $B=\sum_{n\in\mathcal J}P_n'$. Then
$S_n=(I-P_n')S_nP_n'$. Operators acting in different factors commute,
so for $n\ne k$,
\[
 \ip{S_n w}{S_k w}
 =\ip{S_n P_n'(I-P_k')w}{S_k P_k'(I-P_n')w}.
\]
Twice the modulus is at most
$\norm{P_n'(I-P_k')w}_2^2+\norm{P_k'(I-P_n')w}_2^2$.
Summing and using $\norm{S_n w}_2\le\norm{P_n'w}_2$ gives
\[
 \Bigl\lVert\sum_{n\in\mathcal J}S_n w\Bigr\rVert_2^2
 \le\ip{((r+1)B-B^2)w}{w}\le\frac{(r+1)^2}{4}\norm w_2^2.
\]
This proves~(\ref{av:norm}).

(\ref{av:Q}) follows from~\eqref{PiQ} and $\varsigma_n\ge1/2$, since each
of the $r$ matrices $\wh\Pi_nQ_*$ has norm at most $2\ell_n^{-1/2}$.

(\ref{av:eig}) By~\eqref{residue} the restriction of $\Pi_n'$ to the
reducing subspace $\mathfrak E_1$ of $\C^{2m_n}$ has norm one. Hence
there are unit vectors $u_n,v_n\in\mathfrak E_1$ with $\Pi_n'u_n=v_n$
and $(\Pi_n')^*v_n=u_n$. The vector $u_n$ is supported in the first
$3\ell_n$ coordinates and $v_n$ in the last $3\ell_n$ coordinates.
Thus $\Pi_n'v_n=0$ and $(\Pi_n')^*u_n=0$, so that the two-dimensional
space $\mathcal G_n=\operatorname{span}\{u_n,v_n\}$ is invariant under
$\Pi_n'$ and $(\Pi_n')^*$. Moreover $\mathcal G_n$ is orthogonal to
$e_0$ and to $e_{m_n}$. Indeed, $0$ is not congruent to $1$ modulo
$3$, and the index $m_n$ belongs neither to the first nor to the last
$3\ell_n$ coordinates.

Choose $c_1,c_2\in\C$ with $|c_1|^2+|c_2|^2=1$ and
$c_1\overline{c_2}=\lambda/2$, and let $\xi_n=c_1u_n+c_2v_n$. Then
$\xi_n$ is a unit vector, and
\[
 \ip{\Pi_n'\xi_n}{\xi_n}=\ip{c_1v_n}{c_1u_n+c_2v_n}=\frac\lambda2,
 \qquad
 \ip{(\Pi_n')^*\xi_n}{\xi_n}=\frac{\overline\lambda}2 .
\]
Hence the vectors $(\Pi_n'-\tfrac\lambda2I)\xi_n$ and
$((\Pi_n')^*-\tfrac{\overline\lambda}2I)\xi_n$ are orthogonal to
$\xi_n$, and their norms are at most one. Let $\xi$ be the tensor
product of the vectors $\xi_n$, $n\in\mathcal J$, and of a unit vector of
$\mathcal K_0$. The $r$ vectors $(\wh\Pi_n-\tfrac\lambda2I)\xi$ are
mutually orthogonal and have norm at most one, so that
$\norm{(\sum_n\wh\Pi_n-\tfrac{r\lambda}2I)\xi}_2\le\sqrt r$. Hence
\[
 \norm{(D_1-\lambda I)\xi}_2\le\frac{2\sqrt r}{r+1}
 +|\lambda|\,\Bigl|\frac r{r+1}-1\Bigr|\le\frac3{\sqrt r},
\]
and the same computation applies to $D_1^*$ and $\overline\lambda$.
Finally, $Q_*$ is the tensor product of the projections onto
$\operatorname{span}\{e_0,e_{m_n}\}$, $n\in\mathcal J$, and of the
identity of $\mathcal K_0$, and these projections vanish on the spaces
$\mathcal G_n$. The vector $\xi$ and the vectors $\wh\Pi_n^*\xi$ are
tensor products of vectors of the spaces $\mathcal G_n$ and of a
vector of $\mathcal K_0$. Hence $Q_*\xi=0$ and $Q_*D_1^*\xi=0$.
\end{proof}

\section{An invertible transitive operator with intransitive inverse}\label{construction}

\begin{theorem}\label{inverse}
Let $0<\varrho<1$ and $\varepsilon>0$. There is an invertible operator
$A\in\cW(T^3)$ on $H$ with the following properties.
\begin{enumerate}[label=\textup{(\alph*)},ref=\alph*]
\item\label{in:spec} $\sigma(A)=\{z\in\C:\ \varrho\le|z|\le1\}$,
$\norm A\le1+\varepsilon$ and $\norm{A^{-1}}=1/\varrho$.
\item\label{in:pos} $\cW(A^k)=\cW(T^3)$ for every $k\ge1$. In
particular every positive power of $A$ is transitive.
\item\label{in:neg} Every negative power $A^{-k}$, $k\ge1$, has a
non-trivial closed invariant subspace.
\item\label{in:growth} For all non-zero vectors $x,y\in H$, all
integers $k\ge1$ and $r\ge0$ and every real $\theta\ge0$,
\[
 \sup_{n\ge0}\,(1+n)^{-\theta}\,\bigl|\ip{A^{kn+r}x}{y}\bigr|=\infty .
\]
In particular $\sup_{n\ge0}(1+n)^{-\theta}\norm{A^n}=\infty$.
\item\label{in:real} The operators $A$ and $A^{-1}$ are real, that
is, they map $H_\R$ into itself.
\end{enumerate}
\end{theorem}

We shall approximate $A$ in the strong$^*$ operator topology by
operators $I+p(T)$, where
\begin{equation}\label{form}
 p(z)=P(z^3),\qquad P\in\C[z],\qquad P(0)=0,\quad P'(0)\ne0.
\end{equation}
Each approximant has spectrum $\{1\}$ and the same invariant
subspaces as its inverse (Corollary~\ref{noinverse}).

\subsection{Polynomials which are small on the disc}
In this subsection $q$ denotes a polynomial, and no longer the integer
$d_n$ of~\eqref{abbrev}. Write $\norm q_1=\sum_i|\co i(q)|$. This norm
is submultiplicative, and it dominates the supremum of $|q|$ on the
closed unit disc.

Let $p$ be as in~\eqref{form} and $A_0=I+p(T)=I+P(T^3)$. Since
$P'(0)\ne0$, the polynomial $P$ has a local inverse $\phi$, which is
holomorphic in a neighbourhood of zero and fixes zero. The operator
$P(T^3)$ is quasinilpotent, so that $T^3=\phi(A_0-I)$ by the
holomorphic functional calculus. Thus $T^3$ is a limit in norm of
polynomials in $A_0$. We need such polynomials in a prescribed power
of $z$ and with small coefficients. To this end we write
$A_0=(A_0^{\,b})^{1/b}$ with a very large exponent $b$ and expand in
powers of $A_0^{\,b}-I$.

\begin{lemma}\label{peak}
Let $p$ be as in~\eqref{form}, $A_0=I+p(T)$ and $\varkappa\ge1$ an
integer. For $d=d_{n-1}$ and all sufficiently large $n$ there are
non-constant polynomials $q_d$ in $z^\varkappa$ such that, as
$n\to\infty$,
\begin{equation}\label{peakeq}
 (1+\deg q_d)^\theta\norm{q_d}_1\longrightarrow0
 \quad(0\le\theta<1),\qquad
 \norm{q_d(A_0)-T^3}\longrightarrow0.
\end{equation}
\end{lemma}

\begin{proof}
We use the notation of~\eqref{abbrev}, so that $a=(2d)^d$, and we put
$b=\varkappa a$. The constants $C$, $C'$ and $c$ below do not depend
on $n$, and $\phi$ is the local inverse of $P$ fixing zero. On the disc
$|w|\le1/2$ we have $|\log(1+w)|\le\log2$, and therefore
$|(1+w)^{1/b}-1|\le2/b$, where the root takes the value $1$ at $w=0$.
Hence for large $n$ the function
\[
 \Psi(w)=\phi\bigl((1+w)^{1/b}-1\bigr)=\sum_{i\ge1}c_i w^i
\]
is holomorphic in a neighbourhood of this disc and bounded there by
$C/b$. Cauchy's estimate gives $|c_i|\le C2^i/b$. Let
\[
 q_d(z)=\sum_{i=1}^{d-1}c_i(z^b-1)^i .
\]
This is a polynomial in $z^b$, hence in $z^\varkappa$, and it is not
constant, because $q_d'(1)=bc_1=\phi'(0)\ne0$. Its degree is less than $db$,
and $\norm{q_d}_1\le\sum_{i<d}|c_i|2^i\le C4^d/b$. Therefore
\[
 (1+\deg q_d)^\theta\norm{q_d}_1
 \le (1+db)^\theta C4^d/b\longrightarrow0,
\]
since $a=(2d)^d$ and $\theta<1$.

The polynomial $E_d(u)=q_d(1+P(u))-u$ satisfies
$E_d(T^3)=q_d(A_0)-T^3$, and it vanishes to order at least $d$ at
zero. Indeed, for $u$ near zero the number $w=(1+P(u))^b-1$ is small,
$(1+w)^{1/b}=1+P(u)$ and $\Psi(w)=\phi(P(u))=u$. Thus
$E_d(u)=-\sum_{i\ge d}c_iw^i$, and $w=O(u)$. Choose $0<c<1$ so small
that
\[
 |(1+P(u))^b-1|\le \exp(b|P(u)|)-1\le1/4
 \qquad(|u|\le c/b).
\]
This is possible since $P(0)=0$. On this disc
$|q_d(1+P(u))|\le\sum_{i<d}|c_i|4^{-i}\le C/b$, so that $E_d$ is
bounded there by a constant $C'$. Thus, with $\beta=b/c$,
$|[u^i]E_d(u)|\le C'\beta^i$. For $kd\le i<(k+1)d$ we have
$\norm{T^{3i}}\le\norm{T^d}^{3k}$, because $\norm T<1$. Grouping the
terms accordingly, we get
\[
 \norm{E_d(T^3)}
 \le C'd\sum_{k\ge1}\beta^{(k+1)d}\norm{T^d}^{3k}
 =\frac{C'd\,\beta^{2d}\norm{T^d}^3}{1-\beta^d\norm{T^d}^3},
\]
provided that $\beta^d\norm{T^d}^3<1$. By~\eqref{smallpower},
$\beta^{2d}\norm{T^d}^3\le(\varkappa/c)^{2d}a^{3-10d}$ for large $n$.
Since $a=(2d)^d$, this bound tends to zero, even after multiplication
by $d$. Thus the denominator is positive for all large $n$, and the
quotient tends to zero.
\end{proof}

The exponent $\theta=1$ is excluded in~\eqref{peakeq} for a good
reason. For every polynomial $q$ we have
$|q'(1)|\le(\deg q)\norm q_1$, and $q_d'(1)=\phi'(0)=1/P'(0)$ does
not depend on $d$.

\subsection{One extension step}
The following lemma is the inductive step of the construction.
Property~(E1) keeps the bounds for the norms, (E2) provides the new
approximate eigenvector, (E3) says that the operators
$g(A_0)$, $g\in\mathcal F$, and their adjoints are almost unchanged on
$H_{n_0}$, and (E4) keeps the polynomials of $\mathcal Q$ under
control. We use the numbers $\ell_n$ and $\varsigma_n$, the polynomials
$\varpi_n$ of~\eqref{varpin}, and, for $N=t+2r-1$, the projection $Q_*$
of~\eqref{Jstar} and the matrix $D_1$ of~\eqref{Done}.

\begin{lemma}\label{extension}
Let $0<\varrho<1<c_0$ and let $p_0$ be of the form~\eqref{form}.
Suppose that $A_0=I+p_0(T)$ satisfies
$\norm{A_0}<c_0$ and $\norm{A_0^{-1}}<1/\varrho$. Let $\mathcal Q$ be
a finite set of polynomials with $\max_{|z|\le1}|q(z)|<1/2$ for
$q\in\mathcal Q$, and let $\mathcal F$ be a finite set of Laurent
polynomials containing $\mathcal Q\cup\{z\}$. Let $n_0\ge0$,
$\delta>0$ and $\zeta\in\C$ with
$\varrho<|\zeta|<1$. Then there are a polynomial $p_1$ of the
form~\eqref{form}, an integer $N>n_0$ and a unit
vector $v\in H_N$ such that the operator $A_1=I+p_1(T)$ has the
following properties.
\begin{enumerate}[label=\textup{(E\arabic*)},ref=E\arabic*]
\item\label{E1} $\norm{A_1}<c_0$ and $\norm{A_1^{-1}}<1/\varrho$.
\item\label{E2} $\norm{(A_1-\zeta I)v}<\delta$,
$\norm{(A_1^*-\overline\zeta I)v}<\delta$ and $P_{n_0}v=0$.
\item\label{E3} For every $g\in\mathcal F$ and $f\in H_{n_0}$,
\[
 \norm{(g(A_1)-g(A_0))f}\le\delta\norm f,\qquad
 \norm{(g(A_1)^*-g(A_0)^*)f}\le\delta\norm f .
\]
\item\label{E4} For every $q\in\mathcal Q$,
$\norm{q(A_1)}\le\max\{1,\norm{q(A_0)}\}+\delta$.
\end{enumerate}
If $p_0$ has real coefficients, then $p_1$ can be chosen with real
coefficients.
\end{lemma}

\begin{proof}
\emph{Step 1. An auxiliary function.} Choose $\eta>0$ such that
\[
 \eta<|\zeta|-\varrho,\qquad1+\eta<c_0,\qquad
 \max_{|z|\le1+\eta}|q(z)|<1\quad(q\in\mathcal Q).
\]
There are a function $\chi$, holomorphic in a neighbourhood of
$\overline{\mathbb D}$, and a point $\lambda\in\mathbb D$ such that
\begin{equation}\label{chiprop}
 \chi(0)=1,\qquad\chi(\lambda)=\zeta,\qquad
 \varrho+\eta<|\chi(z)|<1+\eta\quad(|z|\le1).
\end{equation}
Indeed, let $g$ be the conformal map of $\mathbb D$ onto the strip
$\log(\varrho+\eta)<\Rea w<\log(1+\eta)$ with $g(0)=0$ and
$g'(0)>0$. The strip is symmetric with respect to the real axis, so
that $z\mapsto\overline{g(\overline z)}$ is a conformal map with the
same properties. By uniqueness, the Taylor coefficients of $g$ are
real. The strip
contains a logarithm of $\zeta$, which is $g(\lambda_0)$ for some
$\lambda_0\in\mathbb D$. Choose $\varrho'<1$ with
$|\lambda_0|<\varrho'$, and let $\chi(z)=\exp(g(\varrho'z))$ and
$\lambda=\lambda_0/\varrho'$. The Taylor coefficients of $\chi$ are real. We write
$\chi(z)-\zeta=(z-\lambda)\,\chi_1(z)$, where $\chi_1$ is holomorphic in
a neighbourhood of $\overline{\mathbb D}$.

\smallskip\noindent\emph{Step 2. A model at a finite level.} Let
$t\ge\max\{n_0,4\}$ be even with $d_t>\deg p_0$, let $r\ge1$ and
$N=t+2r-1$. Here and below $o(1)$ denotes a quantity which tends to
zero as $t\to\infty$ through the even integers, uniformly in $r$. Let
$D_1$ and $Q_*$ be as in~\eqref{Done} and~\eqref{Jstar}, respectively, and let
\[
 D_0=D_1\,(I-Q_*)=(I-Q_*)\,D_1\,(I-Q_*),\qquad
 G_*=Q_*\,(I_{d_N/d_t}\otimes p_0(T_t)).
\]
Here we used that $Q_*D_1=0$. By Lemma~\ref{average}, $D_0$ is a
contraction and $\norm{D_0-D_1}=o(1)$. Since $D_0$ vanishes on the
range of $Q_*$ and $\chi(0)=1$, the matrix
\[
 \Gamma_N=I+G_*+\bigl(\chi(D_0)-I\bigr)
\]
is the orthogonal sum of the restriction of
$I_{d_N/d_t}\otimes(I+p_0(T_t))$ to the range of $Q_*$ and of the
restriction of $\chi(D_0)$ to the range of $I-Q_*$. By von Neumann's
inequality and~\eqref{chiprop},
\[
 \norm{\chi(D_0)}\le1+\eta,\qquad
 \norm{\chi(D_0)^{-1}}\le\frac1{\varrho+\eta},\qquad
 \norm{q(\chi(D_0))}\le1\quad(q\in\mathcal Q).
\]
Since $\io_t$ is an isometric homomorphism and $\hT_t\to T$ in norm,
the norms of $I+p_0(T_t)$, of its inverse and of $q(I+p_0(T_t))$
converge to the norms of $A_0$, of $A_0^{-1}$ and of $q(A_0)$. Hence
there are numbers $c_0'<c_0$ and $c_0''<1/\varrho$ such that, for
large $t$ and all $r$,
\begin{equation}\label{Gammabounds}
 \norm{\Gamma_N}\le c_0',\qquad\norm{\Gamma_N^{-1}}\le c_0'',\qquad
 \norm{q(\Gamma_N)}\le\max\{1,\norm{q(A_0)}\}+o(1)\quad(q\in\mathcal Q).
\end{equation}
By~\eqref{Jstar}, the range of $J_{t,N}$ is
contained in the range of $Q_*$, and
\[
 \Gamma_NJ_{t,N}=J_{t,N}\,(I+p_0(T_t)),\qquad
 \Gamma_N^*J_{t,N}=J_{t,N}\,(I+p_0(T_t))^* .
\]
Let $\wh\Gamma=\io_N(\Gamma_N)$. It follows that $H_t$ reduces
$\wh\Gamma$, and that $\wh\Gamma$ coincides on $H_t$ with
$I+p_0(\hT_t)$. Thus for every Laurent polynomial $g$ and $f\in H_t$,
\begin{equation}\label{Gammaold}
 g(\wh\Gamma)f=g\bigl(I+p_0(\hT_t)\bigr)f,\qquad
 g(\wh\Gamma)^*f=g\bigl(I+p_0(\hT_t)\bigr)^*f .
\end{equation}

\smallskip\noindent\emph{Step 3. An approximate eigenvector.} Let
$\xi\in\C^{d_N}$ be the unit vector of
Lemma~\ref{average}(\ref{av:eig}) for the point $\lambda$. Since
$Q_*\xi=0$ and $Q_*D_1^*\xi=0$, we have
\[
 D_0\xi=D_1\xi,\qquad D_0^*\xi=(I-Q_*)D_1^*\xi=D_1^*\xi,\qquad
 G_*\xi=G_*^*\xi=0 .
\]
For the last two identities note that $Q_*$ commutes with
$I_{d_N/d_t}\otimes p_0(T_t)$. Now
$\chi(D_0)-\zeta I=\chi_1(D_0)(D_0-\lambda I)$, the two factors
commute, and $\norm{\chi_1(D_0)}\le\sup_{\mathbb D}|\chi_1|$ by von
Neumann's inequality. The same holds for the adjoints. By
Lemma~\ref{average} we obtain
\begin{equation}\label{Gammaeig}
 \norm{(\Gamma_N-\zeta I)\xi}_2\le\frac{c_4'}{\sqrt r},\qquad
 \norm{(\Gamma_N^*-\overline\zeta I)\xi}_2\le\frac{c_4'}{\sqrt r},
\end{equation}
with the constant $c_4'=3\sup_{\mathbb D}|\chi_1|$, which depends
only on $\chi$ and $\lambda$. Moreover
$J_{t,N}^*\xi=J_{t,N}^*Q_*\xi=0$, by~\eqref{Jstar}.

\smallskip\noindent\emph{Step 4. Realisation by a polynomial.}
Apply Lemma~\ref{two} with $h=p_0$. Since $\norm{p_0(T_t)}$ is
bounded, we obtain $g_1=h_N\in z^6\C[z^3]$ with
$\norm{g_1(T_N)-G_*}=o(1)$.
Let
\[
 \varpi=\frac2{r+1}\sum_{n\in\mathcal J}\frac{\varpi_n}{\varsigma_n},
 \qquad D'=\varpi(T_N).
\]
By~\eqref{varpin} we have $\varpi\in z^6\C[z^3]$. Since
$\varsigma_n\ge1/2$, \eqref{carryN} gives
\[
 \norm{D'-D_1}\le4\max_{n\in\mathcal J}
 \bigl(a_n^{-d_{n-1}/5}+2C_{d_n}^{-40}\bigr)=o(1).
\]
Hence $\norm{D'-D_0}=o(1)$.

Choose $s>1$ smaller than the radius of convergence of the Taylor
series of $\chi$. Since $\norm{D'}\le s$ for large $t$, telescoping gives
\[
 \norm{\chi(D')-\chi(D_0)}
 \le \norm{D'-D_0}\sum_{i\ge1}i\,|\co i(\chi)|\,s^{i-1}=o(1).
\]
Reduce the Taylor series of
$g_1(z)+\chi(\varpi(z))-1$ modulo $z^{d_N}$. Since $\chi(0)=1$
and $T_N^{d_N}=0$, this gives a polynomial $g_2\in z^6\C[z^3]$
of degree less than $d_N$ with $g_2(T_N)=g_1(T_N)+\chi(D')-I$. Let
\[
 p_1(z)=g_2(z)+\tau z^3,\qquad A_1=I+p_1(T),
\]
where $\tau\ne0$ is a small real number. Then $p_1$ has the
form~\eqref{form},
$\deg p_1<d_N$, and
\[
 \norm{I+p_1(T_N)-\Gamma_N}\le|\tau|+o(1).
\]
In particular the norms $\norm{p_1(T_N)}$ are bounded by a constant
which depends only on $c_0$. By~\eqref{transfer} we get
$\norm{p_1(T)-\io_N(p_1(T_N))}=o(1)$. Therefore
\begin{equation}\label{AGamma}
 \norm{A_1-\wh\Gamma}\le|\tau|+o(1).
\end{equation}
If $p_0$ has real coefficients, then so have $g_1$, $\varpi$, $g_2$
and $p_1$.

\smallskip\noindent\emph{Step 5. Conclusion.} Let $v=V_N\xi\in H_N$.
We choose first $r$ so large that $c_4'/\sqrt r<\delta/3$, then $t$
large and $|\tau|$ small. By~\eqref{AGamma}
and~\eqref{Gammabounds}, $\norm{A_1}<c_0$, and $A_1$ is invertible
with $\norm{A_1^{-1}}<1/\varrho$ and
$\norm{A_1^{-1}-\wh\Gamma^{-1}}$ as small as we wish. This
is~(\ref{E1}). By~\eqref{AGamma} and~\eqref{Gammaeig} the two
inequalities of~(\ref{E2}) hold. Moreover
$\norm{P_tv}=\norm{J_{t,N}^*\xi}_2=0$, so that $P_{n_0}v=0$.

On a set of invertible operators with uniformly bounded norms and
inverse norms, each Laurent polynomial is Lipschitz, by telescoping
and the identity for the difference of two inverses. Consequently
\[
 \norm{g(A_1)-g(\wh\Gamma)}
 +\norm{g(I+p_0(\hT_t))-g(A_0)}\le C|\tau|+o(1)
 \qquad(g\in\mathcal F),
\]
with a common constant since $\mathcal F$ is finite. Now
\eqref{Gammaold} gives~(\ref{E3}) and \eqref{Gammabounds} gives
(\ref{E4}).
\end{proof}

\subsection{Proof of Theorem~\ref{inverse}}
Let $c_0=1+\varepsilon$, and let
$\delta_j=2^{-j-4}$ and $\bar\delta_j=\sum_{i\ge j}\delta_i=2^{-j-3}$
for $j\ge0$. Let $(\zeta_j)_{j\ge0}$ be a sequence in the open annulus
$\varrho<|z|<1$ such that every point of the closed annulus is the
limit of a subsequence. Let $\tau_0=\min\{\varepsilon,1-\varrho\}/2$
and
\[
 A_0=I+\tau_0\,T^3,\qquad n_0=0 .
\]
Since $\norm T<1$, we have $\norm{A_0}<c_0$ and
$\norm{A_0^{-1}}\le1/(1-\tau_0)<1/\varrho$. We construct inductively
polynomials $p_j$ of the form~\eqref{form} with real coefficients,
starting with $p_0(z)=\tau_0 z^3$,
operators $A_j=I+p_j(T)$ with $\norm{A_j}<c_0$ and
$\norm{A_j^{-1}}<1/\varrho$, levels $n_0<n_1<\cdots$, polynomials
$q_j$, integers $k_j>j$ and unit vectors $v_j$. Suppose that
$A_j$ and $n_j$ have been constructed.

\begin{enumerate}[label=\textup{(\roman*)}]
\item By Lemma~\ref{peak} with $\theta=1/2$ and since
$\norm{T^3}<1$ we can choose a polynomial $q_j$ in $z^{(j+1)!}$
of degree $s_j$ such that
\[
 (1+s_j)^{1/2}\norm{q_j}_1<2^{-j-2},\qquad
 \norm{q_j(A_j)}\le1,\qquad \norm{q_j(A_j)-T^3}<2^{-j-2}.
\]
\item Since $\sigma(A_j)=\{1\}$, the spectral radius formula gives
an integer $k_j>j$ such that
\[
 \norm{A_j^{\,k_j}}\le(1+2^{-j})^{k_j},\qquad
 \bigl\lVert(\varrho A_j^{-1})^{k_j}\bigr\rVert\le2^{-j}.
\]
\item Apply Lemma~\ref{extension} to $A_j$ with the level $n_j$,
the point $\zeta_j$, the number $\delta_j$ and the finite sets
\[
 \mathcal Q_j=\bigl\{q_i,\ \tfrac14z^{k_i}:\ 0\le i\le j\bigr\},
 \qquad\mathcal F_j=\mathcal Q_j\cup\{z\}\cup\{z^{-k_i}:\ 0\le i\le j\}.
\]
This is possible because the polynomials in $\mathcal Q_j$ have
modulus less than $1/2$ on the closed unit disc. We obtain $A_{j+1}$,
a level $n_{j+1}>n_j$ and a unit vector $v_j\in H_{n_{j+1}}$.
\end{enumerate}

\smallskip\noindent\emph{The limit.} By~(\ref{E3}),
$\norm{(A_{i+1}-A_i)f}\le\delta_i\norm f$ for $f\in H_{n_j}$ and
$i\ge j$, and the same holds for the adjoints. Since the operators
$A_j$ are uniformly bounded and the union of the spaces $H_n$ is
dense, the sequences $(A_j)$ and $(A_j^*)$ converge strongly. Let $A$
be the strong limit of $(A_j)$. Then $A_j^*\to A^*$ strongly,
$\norm A\le c_0$, and
\begin{equation}\label{invlevel}
 \norm{(A-A_j)f}\le\bar\delta_j\norm f,\qquad
 \norm{(A^*-A_j^*)f}\le\bar\delta_j\norm f\qquad(f\in H_{n_j}).
\end{equation}
Since $A_j\in\C[T^3]$, we have $A\in\cW(T^3)$. Since
$\norm{A_j^{-1}}<1/\varrho$, we have
$\norm{A_jf}\ge\varrho\norm f$ and $\norm{A_j^*f}\ge\varrho\norm f$
for all $f$ and $j$. Hence $A$ and $A^*$ are bounded below by
$\varrho$. Thus $A$ is invertible and $\norm{A^{-1}}\le1/\varrho$.
The identity $A_j^{-1}-A^{-1}=A_j^{-1}(A-A_j)A^{-1}$ shows that
$A_j^{-1}\to A^{-1}$ strongly, and in the same way
$(A_j^{-1})^*\to(A^{-1})^*$ strongly. Consequently
$g(A_j)\to g(A)$ in the strong$^*$ operator topology for every
Laurent polynomial $g$. Also $A^{-1}\in\cW(T^3)$, since
$A_j^{-1}=\sum_{i\ge0}(-p_j(T))^i$ in norm by quasinilpotence.

\smallskip\noindent\emph{The spectrum.} By~(\ref{E2})
and~\eqref{invlevel}, applied with $j+1$ in place of $j$,
\begin{equation}\label{inveig}
 \norm{(A-\zeta_jI)v_j}\le\delta_j+\bar\delta_{j+1}=\bar\delta_j,
 \qquad\norm{(A^*-\overline{\zeta_j}I)v_j}\le\bar\delta_j,\qquad
 P_{n_j}v_j=0 .
\end{equation}
The vectors $v_j$ are orthonormal, because
$v_j\in H_{n_{j+1}}\ominus H_{n_j}$. By~\eqref{inveig} every limit
point of the sequence $(\zeta_j)$ belongs to the
approximate point spectrum of $A$, so that $\sigma(A)$ contains the
closed annulus. In particular $\varrho\in\sigma(A)$ and
$\norm{A^{-1}}=1/\varrho$. The spectrum of $A$ is contained in the set
$|z|\ge\varrho$. Let $j\ge0$ and $g(z)=z^{k_j}/4$. By~(\ref{E4}),
applied at the steps $i\ge j$,
\[
 \norm{g(A_{i+1})}\le\max\{1,\norm{g(A_i)}\}+\delta_i\qquad(i\ge j).
\]
Since $g(A_i)\to g(A)$ strongly, it follows that
\[
 \norm{A^{k_j}}\le4\max\bigl\{1,\tfrac14(1+2^{-j})^{k_j}\bigr\}
 +4\bar\delta_j\le5\,(1+2^{-j})^{k_j}.
\]
Taking the roots of order $k_j$ and letting $j\to\infty$ we see that
the spectral radius of $A$ is at most one. This
proves~(\ref{in:spec}).

\smallskip\noindent\emph{The positive powers.}
Fix $j$. By~(\ref{E3}) and~(\ref{E4}) applied to $q_j$ at all
steps $i\ge j$, and by the choice of $q_j$,
\[
 \norm{q_j(A)}\le1+\bar\delta_j,\qquad
 \norm{(q_j(A)-T^3)f}\le\bigl(2^{-j-2}+\bar\delta_j\bigr)\norm f
 \quad(f\in H_{n_j}).
\]
The second estimate holds also for the adjoints, by~(\ref{E3}) and
the norm approximation at step $j$. Since the spaces $H_{n_j}$
increase and have dense union, $q_j(A)\to T^3$ in the strong$^*$
operator topology. For each fixed $k\ge1$ and all $j+1\ge k$,
$q_j$ is a polynomial in $z^k$. Hence $T^3\in\cW(A^k)$ and
\[
 \cW(T^3)\subseteq\cW(A^k)\subseteq\cW(A)\subseteq\cW(T^3).
\]
Since $T^3$ is transitive, so is $A^k$. This proves~(\ref{in:pos}).

\smallskip\noindent\emph{Growth of the matrix coefficients.}
Let $x,y\in H$ be non-zero vectors, let $k\ge1$, $r\ge0$ and
$\theta\ge0$, and suppose that
$|\ip{A^{kn+r}x}{y}|\le C(1+n)^\theta$ for all $n\ge0$. Choose an
integer $L_0>2\theta$ and let $L\ge L_0$. For $j+1\ge k$ the
polynomial $q_j^L$ is a polynomial in $z^k$, say
$q_j(z)^L=\sum_nb_nz^{kn}$. Its degree is $Ls_j$, and the coefficient
norm is submultiplicative. Hence
\[
 \sum_n(1+n)^\theta|b_n|
 \le(1+Ls_j)^\theta\norm{q_j}_1^L
 \le L^\theta\bigl((1+s_j)^{1/2}\norm{q_j}_1\bigr)^L
 \longrightarrow0\qquad(j\to\infty),
\]
and therefore
$\ip{q_j(A)^LA^rx}{y}=\sum_nb_n\ip{A^{kn+r}x}{y}\to0$. But $q_j(A)$
is uniformly bounded and converges strongly to $T^3$, so that
$q_j(A)^L$ converges strongly to $T^{3L}$. Thus
$\ip{T^{3L}A^rx}{y}=0$ for every $L\ge L_0$. The operator
$T^{3L_0}A^r$ is not zero and commutes with $T$, so that it is
injective by~\cite[Theorem~5.3]{BO}. Hence the vector
$w=T^{3L_0}A^rx$ is not zero, and $y$ is orthogonal to the vectors
$T^{3i}w$, $i\ge0$. Since $T^3$ is transitive, these vectors span a
dense subspace, and $y=0$. This contradiction
proves~(\ref{in:growth}).

\smallskip\noindent\emph{Reality.} By Lemma~\ref{extension} the
polynomials $p_j$ have real coefficients. Hence the operators $A_j$
and $A_j^{-1}$ are real, and so are their strong limits $A$ and
$A^{-1}$. This proves~(\ref{in:real}).

\smallskip\noindent\emph{The negative powers.} The operator
$\mathcal C=\varrho A^{-1}$ is a contraction, and its spectrum
$\{w:\ \varrho\le|w|\le1\}$ contains the unit circle. By the theorem
of Brown, Chevreau and Pearcy~\cite{BCP}, $\mathcal C$ has a
non-trivial closed invariant subspace. It is invariant under
$A^{-k}$ for every $k\ge1$. This proves~(\ref{in:neg}). \qed

\section{The negative powers}\label{negative}

The use of the theorem of Brown, Chevreau and Pearcy can be avoided,
and more can be said about the negative powers of $A$. We first
give the argument for a general contraction.

\subsection{Contractions with many approximate eigenvalues}
Let $\mathcal A$ be the disc algebra of the
continuous functions on $\overline{\mathbb D}$ which are holomorphic
in $\mathbb D$, with the supremum norm, and let $\mathcal Y$ be the
closed linear span, in the dual space $\mathcal A^*$, of the
evaluations $\delta_\lambda$ at the points $\lambda\in\mathbb D$. For
$h\in H^\infty$ and $0<s<1$ let $h_s(z)=h(sz)$. Recall the algebras
$\cW_\Gamma(B)$ and $H^\infty_\Gamma$ of the Introduction. A subset
$\cN$ of $\mathbb D$ is \emph{dominating} if
$\sup_{\lambda\in\cN}|h(\lambda)|=\norm h_\infty$ for every
$h\in H^\infty$. By the maximum principle, every annulus
$\{\lambda:\varrho_0<|\lambda|<1\}$ with $0\le\varrho_0<1$ is
dominating. Another example will be used in Section~\ref{rittsec}.

\begin{proposition}\label{dualprop}
Let $B$ be a contraction on a Hilbert space $\mathcal H$ such that
$B^{*k}\to0$ strongly as $k\to\infty$. Let $\cN\subseteq\mathbb D$ be a dominating set, and
suppose that for every $\lambda\in\cN$
there is a sequence $(h_\nu)$ of unit vectors which tends to zero
weakly, such that $\norm{(B-\lambda I)h_\nu}\to0$ and
$\norm{(B^*-\overline\lambda I)h_\nu}\to0$.
\begin{enumerate}[label=\textup{(\alph*)},ref=\alph*]
\item\label{du:calc} There is a unital homomorphism $h\mapsto h(B)$
from $H^\infty$ into $\cW(B)$ which extends the polynomial functional
calculus and is completely isometric. For every $r\ge1$ and every
matrix $(h_{ij})$ of functions in $H^\infty$,
\[
 \bigl\lVert\bigl(h_{ij}(B)\bigr)_{i,j<r}\bigr\rVert
 =\sup_{\lambda\in\mathbb D}\bigl\lVert\bigl(h_{ij}(\lambda)\bigr)_{i,j<r}\bigr\rVert .
\]
Moreover $h_s(B)^*\to h(B)^*$ in the strong operator topology as
$s\uparrow1$. In particular $h_s(B)\to h(B)$ in the weak operator
topology.
\item\label{du:fact} For $x,y\in\mathcal H$ the functional
$F_{x,y}(p)=\ip{p(B)x}{y}$ on $\mathcal A$ belongs to $\mathcal Y$.
Conversely, given $\varepsilon>0$, every $\Phi\in\mathcal Y$ is of
the form $\Phi=F_{x,y}$ with
$\norm x\,\norm y\le(1+\varepsilon)\norm\Phi$.
\item\label{du:seq} For every $\Phi\in\mathcal Y$ and $\varepsilon>0$
there are two orthogonal sequences $(x_i)_{i\ge1}$ and $(y_k)_{k\ge1}$
in $\mathcal H$ such that
\[
 F_{x_i,y_k}=\delta_{ik}\Phi,\qquad
 \norm{x_i}^2,\ \norm{y_k}^2\le(1+\varepsilon)\norm\Phi .
\]
Here orthogonality is required within each sequence.
\item\label{du:alg} $\cW(B)=\{h(B):\ h\in H^\infty\}$, and for every
additive submonoid $\Gamma$ of $\N_0$,
\[
 \cW_\Gamma(B)=\{h(B):\ h\in H^\infty_\Gamma\}.
\]
In particular, for every $k\ge1$ the algebra $\cW(B^k)$ consists of
the operators $h(B)$ such that $h$ is a power series in $z^k$.
\item\label{du:lat} For positive integers $i$ and $j$,
$\Lat B^i\subseteq\Lat B^j$ if and only if $i$ divides $j$. In
particular every power of $B$ has a non-trivial closed invariant
subspace.
\end{enumerate}
\end{proposition}

We prove~(\ref{du:fact}) and~(\ref{du:seq}) together. Following the
method of Brown, Chevreau and Pearcy~\cite{BCP}, we approximate
functionals by finite linear combinations of evaluations and realise
each evaluation approximately by a unit vector. Choosing these vectors
orthogonal to all the preceding ones allows us to add the squares
of the norms of successive corrections.

\begin{proof}
(\ref{du:calc}) We use the standard model of a contraction whose
adjoint is strongly stable. Let $D_*=(I-BB^*)^{1/2}$, and let
$H^2(\mathcal H)$ be the Hardy space of the power series
$\sum_ix_iz^i$ with coefficients $x_i\in\mathcal H$ such that
$\sum_i\norm{x_i}^2<\infty$. For $x\in\mathcal H$ let
$Vx=\sum_i(D_*B^{*i}x)z^i$. Then
\[
 \norm{Vx}^2=\sum_{i\ge0}\bigl(\norm{B^{*i}x}^2-\norm{B^{*(i+1)}x}^2\bigr)
 =\norm x^2-\lim_{i\to\infty}\norm{B^{*i}x}^2=\norm x^2 .
\]
So $V$ is an isometry, and $VB^*=M_z^*V$, where $M_z$ is
multiplication by $z$ on $H^2(\mathcal H)$. For $h\in H^\infty$ let
$M_h$ be multiplication by $h$ on $H^2(\mathcal H)$, and define
\[
 h(B)=V^*M_hV .
\]
The range of $V$ is invariant under $M_z^*$, hence under $M_h^*$ for
every $h\in H^\infty$, because $M_h^*$ is the strong limit of the
operators $h_s(M_z)^*$ as $s\uparrow1$. This convergence follows
first on vector polynomials by convergence of the coefficients,
then on the whole space by uniform boundedness. It follows that
$h\mapsto h(B)$ is a unital homomorphism which extends the polynomial
calculus, that
$\norm{(h_{ij}(B))}\le\norm{(M_{h_{ij}})}=\sup_\lambda\norm{(h_{ij}(\lambda))}$
for matrices, and that $h(B)^*=V^*M_h^*V$ is the strong limit of the
operators $h_s(B)^*$. The operators $h_s(B)$ are given by power series
in $B$ converging in norm. Thus $h(B)\in\cW(B)$.

For the reverse inequality let $\lambda\in\cN$ and let
$(h_\nu)$ be the corresponding unit vectors. For $h\in H^\infty$ we have
$h(z)-h(\lambda)=(z-\lambda)g(z)$ with $g\in H^\infty$, so that
\begin{equation}\label{discdiv}
 \norm{(h(B)-h(\lambda)I)h_\nu}\le\norm g_\infty\,\norm{(B-\lambda I)h_\nu}
 \longrightarrow0 .
\end{equation}
Applying a matrix $(h_{ij}(B))_{i,j<r}$ to the vectors
$(c_jh_\nu)_{j<r}$ of $\mathcal H^{(r)}$, where $(c_j)\in\C^r$, we get
$\norm{(h_{ij}(B))}\ge\norm{(h_{ij}(\lambda))}$. The norm of the matrix
$(h_{ij}(\lambda))$ is the supremum of the numbers
$|\sum_{i,j}\overline{b_i}\,h_{ij}(\lambda)\,a_j|$ over the unit
vectors $(a_j)$ and $(b_i)$ of $\C^r$. Since $\cN$ is dominating, the
supremum of the right hand side over $\cN$ is its supremum over
$\mathbb D$.

(\ref{du:fact}) \emph{Step 1. $F_{x,y}\in\mathcal Y$.} We have
$F_{x,y}(p)=\ip{M_pVx}{Vy}$. Approximating $Vx$ and $Vy$ in
$H^2(\mathcal H)$ by polynomials with coefficients in $\mathcal H$,
and using $\norm{M_p}\le\norm p_\infty$, we see that $F_{x,y}$ is a
limit in the norm of $\mathcal A^*$ of functionals which depend on
finitely many Taylor coefficients of $p$. Each Taylor coefficient is
given by a Cauchy integral over a circle $|\lambda|=s<1$, on
which $\lambda\mapsto\delta_\lambda$ is continuous for the norm of
$\mathcal A^*$. So it belongs to $\mathcal Y$.

\smallskip\noindent\emph{Step 2. The unit ball of $\mathcal Y$.} Let
$\Lambda$ be a bounded linear functional on $\mathcal Y$, and let
$g(\lambda)=\Lambda(\delta_\lambda)$. The function $g$ is holomorphic
in $\mathbb D$, because $\delta_\lambda$ is given by a power series in
$\lambda$ which converges in the norm of $\mathcal A^*$, and
$|g|\le\norm\Lambda$. If $\Phi=\sum_ic_i\delta_{\lambda_i}$ is a
finite linear combination of evaluations, then
\begin{equation}\label{radial}
 \Lambda(\Phi)=\sum_ic_i\,g(\lambda_i)=\lim_{s\uparrow1}\Phi(g_s),
\end{equation}
where $g_s\in\mathcal A$ and
$\norm{g_s}_\infty\le\norm g_\infty$. Hence
$\norm\Lambda=\sup_{\lambda\in\mathbb D}|\Lambda(\delta_\lambda)|$,
and since $\cN$ is dominating this is the supremum over $\cN$. By the
Hahn--Banach theorem the closed absolutely convex hull of the
evaluations at the points of $\cN$ is the unit ball of $\mathcal Y$.
Conversely, let $g\in H^\infty$. The limit
$\Lambda_g(\Phi)=\lim_{s\uparrow1}\Phi(g_s)$ exists for every finite
linear combination $\Phi$ of evaluations, hence for every
$\Phi\in\mathcal Y$, because the functionals $\Phi\mapsto\Phi(g_s)$
are uniformly bounded. Thus $g\mapsto\Lambda_g$ is an isometric
isomorphism of $H^\infty$ onto the dual space of $\mathcal Y$, and
$\Lambda_g(\delta_\lambda)=g(\lambda)$.

\smallskip\noindent\emph{Step 3. Simultaneous approximation.}
Let $(\Delta_{ik})_{1\le i,k\le n}$ be a matrix of elements of
$\mathcal Y$, let $\mathcal Z\subset\mathcal H$ be finite and let
$\eta>0$. We can find vectors $u_i,v_k$ perpendicular to $\mathcal Z$,
orthogonal within each of the two families, such that
\begin{equation}\label{correction}
\begin{aligned}
 &\norm{u_i}^2\le\sum_k\norm{\Delta_{ik}},\qquad
   \norm{v_k}^2\le\sum_i\norm{\Delta_{ik}},\\
 &\norm{F_{u_i,v_k}-\Delta_{ik}}<\eta,\qquad
   \norm{F_{u_i,w}},\ \norm{F_{w,v_k}}<\eta
   \quad(w\in\mathcal Z).
\end{aligned}
\end{equation}
Indeed, by Step~2, approximate each $\Delta_{ik}$ within $\eta/2$ by
$\sum_{a\in I_{ik}}c_a\delta_{\lambda_a}$, with
$\sum_{a\in I_{ik}}|c_a|\le\norm{\Delta_{ik}}$ and
$\lambda_a\in\cN$. Use disjoint finite index sets $I_{ik}$
and omit zero coefficients.
Let $p\in\mathcal A$ with $\norm p_\infty\le1$, and let
$\lambda\in\mathbb D$. The function $(p-p(\lambda))/(z-\lambda)$ has
supremum norm at most $2/(1-|\lambda|)$. Hence, as
in~\eqref{discdiv}, for every unit vector $h$
\begin{equation}\label{fact1}
 \norm{(p(B)-p(\lambda)I)h}\le\frac{2\,\norm{(B-\lambda I)h}}{1-|\lambda|},
 \qquad
 \norm{(p(B)^*-\overline{p(\lambda)}I)h}
 \le\frac{2\,\norm{(B^*-\overline\lambda I)h}}{1-|\lambda|}.
\end{equation}
For each $a$ choose a unit vector $h_a$ so that both errors on the
right of~\eqref{fact1} for $\lambda_a$ are as small as desired.
We may require the $h_a$ to be orthonormal and perpendicular to
$\mathcal Z$. Indeed, at each choice the projection of the weakly null
sequence in the hypothesis onto the finite-dimensional span of
$\mathcal Z$ and the preceding vectors tends to zero in norm. Subtract
this projection and normalise. Put
\[
 u_i=\sum_k\sum_{a\in I_{ik}}\frac{c_a}{\sqrt{|c_a|}}h_a,\qquad
 v_k=\sum_i\sum_{a\in I_{ik}}\sqrt{|c_a|}\,h_a .
\]
Orthogonality gives the norm bounds. By~\eqref{fact1},
$F_{h_a,h_b}$ is arbitrarily close to $\delta_{ab}\delta_{\lambda_a}$
in $\mathcal A^*$, and $F_{h_a,w}$ and $F_{w,h_a}$ are arbitrarily
small for $w\in\mathcal Z$. Since the sums are finite, this gives
\eqref{correction}.

\smallskip\noindent\emph{Step 4. Exact representation.}
Assume $\Phi\ne0$, the other case being immediate. Choose
$\eta_0=0$ and $\eta_n>0$ for $n\ge1$ such that
$\sum_{n\ge1}n\eta_n\le\varepsilon\norm\Phi$.
At step $n$, append $x_n=y_n=0$ to the two families already
constructed and put
\[
 \Delta_{ik}=\delta_{ik}\Phi-F_{x_i,y_k}\qquad(1\le i,k\le n).
\]
Apply Step~3 with tolerance $\eta_n/3$ and with all vectors used so
far, including the earlier increments, in $\mathcal Z$. Replace
$x_i,y_k$ by $x_i+u_i,y_k+v_k$. The new errors have norm at most
$\eta_n$ by~\eqref{correction}. Before the correction, the old
entries had errors at most $\eta_{n-1}$, and the only non-zero new
entry of $(\Delta_{ik})$ was $\Delta_{nn}=\Phi$. Thus
\[
 \norm{u_i}^2,\ \norm{v_i}^2
 \le \mathbf 1_{\{i=n\}}\norm\Phi+(n-1)\eta_{n-1}.
\]
All increments of the first family, over all indices and steps, are
mutually orthogonal, and the same holds for the second family. For
each index the series therefore converges in norm, with squared norm
of its sum at most $(1+\varepsilon)\norm\Phi$. Denote the limits again
by $x_i,y_k$. Since $\norm{F_{x,y}}\le\norm x\,\norm y$, passage to
the limit gives $F_{x_i,y_k}=\delta_{ik}\Phi$. This proves
(\ref{du:seq}) and, by taking $i=k=1$, the converse in~(\ref{du:fact}).

(\ref{du:alg}) Let $S\in\cW(B)$. If $\sum_iF_{x_i,y_i}=0$ for finitely
many vectors, then $\sum_i\ip{p(B)x_i}{y_i}=0$ for every polynomial
$p$, and therefore $\sum_i\ip{Sx_i}{y_i}=0$, because $S$ is a limit of
polynomials in $B$ in the weak operator topology. By~(\ref{du:fact})
there is a well defined linear functional $\Lambda$ on $\mathcal Y$
with
\[
 \Lambda(F_{x,y})=\ip{Sx}{y}\qquad(x,y\in\mathcal H),
\]
and $\norm\Lambda\le\norm S$ by letting $\varepsilon\downarrow0$
in~(\ref{du:fact}). Let
$h(\lambda)=\Lambda(\delta_\lambda)$. As in Step~2, $h\in H^\infty$.
By~\eqref{radial},
$\Lambda(\Phi)=\lim_{s\uparrow1}\Phi(h_s)$ for all finite
linear combinations $\Phi$ of evaluations, hence for all
$\Phi\in\mathcal Y$, because the functionals
$\Phi\mapsto\Phi(h_s)$ are uniformly bounded. For
$\Phi=F_{x,y}$ this gives
$\ip{Sx}{y}=\lim_s\ip{h_s(B)x}{y}=\ip{h(B)x}{y}$,
by~(\ref{du:calc}). Thus $S=h(B)$.

Let $\Gamma$ be an additive submonoid of $\N_0$. If
$h\in H^\infty_\Gamma$, then $h(B)$ is the weak limit of the operators
$h_s(B)$, which are norm limits of linear combinations of the powers
$B^n$ with $n\in\Gamma$. So $h(B)\in\cW_\Gamma(B)$. Conversely let
$h(B)\in\cW_\Gamma(B)$, and let $j\in\N_0\setminus\Gamma$. The
functional $p\mapsto\co j(p)$ belongs to
$\mathcal Y$, by Step~1. By~(\ref{du:fact}) there are
$x,y\in\mathcal H$ with
\begin{equation}\label{coefffunct}
 \ip{B^ix}{y}=\begin{cases}1&\text{if }i=j,\\ 0&\text{if }i\ne j
 \end{cases}\qquad(i\ge0).
\end{equation}
The functional $S\mapsto\ip{Sx}{y}$ is continuous for the weak
operator topology and vanishes on the powers $B^n$ with $n\in\Gamma$,
hence on $h(B)$. On the other hand
$\ip{h(B)x}{y}=\lim_s\ip{h_s(B)x}{y}=\co j(h)$. Thus
$h\in H^\infty_\Gamma$. The last assertion is the case
$\Gamma=k\N_0$, since $\cW_{k\N_0}(B)=\cW(B^k)$.

(\ref{du:lat}) If $i$ divides $j$, then $B^j$ is a power of $B^i$.
Suppose that $i$ does not divide $j$, and let $x,y$ be as
in~\eqref{coefffunct}. The closed linear span of the vectors
$B^{ik}x$, $k\ge0$, is invariant under $B^i$ and orthogonal to $y$,
and it does not contain $B^jx$. So it is not invariant under $B^j$.

Taking $i=2$ and $j=1$ already gives a non-trivial subspace invariant
under $B^2$. For a subspace invariant under every power, use
(\ref{du:seq}) with $\Phi=\delta_0$. The closed span of
$B^nx_1$, $n\ge0$, contains $x_1\ne0$ and is orthogonal to $y_2\ne0$.
\end{proof}

If the contraction $B$ of Proposition~\ref{dualprop} is invertible,
then part~(\ref{du:lat}) is also a consequence of
Theorem~\ref{lattice}, and part~(\ref{du:seq}) gives an invariant
subspace to which that theorem applies with an infinite-dimensional
space $\cE$.

\begin{corollary}\label{infiniteindex}
Let $B$ be an invertible contraction which satisfies the hypotheses
of Proposition~\textup{\ref{dualprop}}. There is a closed subspace $M$
of $\mathcal H$ such that $BM\subsetneq M$ and
$M\ominus BM$ is infinite-dimensional.
\end{corollary}

\begin{proof}
By Proposition~\ref{dualprop}(\ref{du:seq}), applied to the
evaluation $\delta_0$, there are sequences $(x_i)$ and $(y_k)$ such
that $\ip{B^nx_i}{y_k}=1$ if $i=k$ and $n=0$, and
$\ip{B^nx_i}{y_k}=0$ otherwise. Let $M$ be the closed linear span of
the vectors $B^nx_i$, $n\ge0$, $i\ge1$. Since $B$ is invertible, $BM$
is the closed linear span of the vectors $B^nx_i$ with $n\ge1$. Each
$y_k$ is orthogonal to $BM$. Let $P$ be the orthogonal projection of
$M$ onto $M\ominus BM$. If $\sum_ic_iPx_i=0$ for a finite family of
scalars, then $\sum_ic_ix_i\in BM$, and taking the inner product with
$y_k$ we get $c_k=0$. Hence the vectors $Px_i$ are linearly
independent.
\end{proof}

\subsection{Distance formulas and hyperreflexivity}
Let $\mathcal S$ be a linear space of operators on $\mathcal H$. For
a bounded operator $R$ on $\mathcal H$ let, as in the Introduction,
\[
 \dist(R,\mathcal S)=\inf_{S\in\mathcal S}\norm{R-S},\qquad
 r_{\mathcal S}(R)=\sup\bigl\{|\ip{Rx}{y}|:\ \norm x\le1,\
 \norm y\le1,\ y\perp\mathcal Sx\bigr\}.
\]
Then $r_{\mathcal S}(R)\le\dist(R,\mathcal S)$, because
$\ip{Rx}{y}=\ip{(R-S)x}{y}$ for $S\in\mathcal S$ and
$y\perp\mathcal Sx$. The approximation scheme of the preceding proof
gives inequalities in the other direction.

\begin{proposition}\label{reflexive}
Let $B$ be as in Proposition~\textup{\ref{dualprop}}, and let
$\mathcal S$ be a linear subspace of $\cW(B)$ which is closed in the
weak operator topology.
\begin{enumerate}[label=\textup{(\alph*)},ref=\alph*]
\item\label{re:inside} $\dist(R,\mathcal S)=r_{\mathcal S}(R)$ for
every $R\in\cW(B)$.
\item\label{re:hyper} $\dist(R,\mathcal S)\le3\,r_{\mathcal S}(R)$ for
every bounded operator $R$ on $\mathcal H$. Thus $\mathcal S$ is
hyperreflexive with constant at most $3$, and in particular
reflexive.
\item\label{re:power} $\dist(B^j,\cW_\Gamma(B))=1$ for every additive
submonoid $\Gamma$ of $\N_0$ and every $j\in\N_0\setminus\Gamma$.
\end{enumerate}
\end{proposition}

\begin{proof}
We use the notation of the proof of Proposition~\ref{dualprop}. By
Step~2 of that proof, $g\mapsto\Lambda_g$ is an isometric isomorphism
of $H^\infty$ onto the dual space of $\mathcal Y$, and by
Proposition~\ref{dualprop}(\ref{du:calc})
\begin{equation}\label{pairing}
 \ip{g(B)x}{y}=\lim_{s\uparrow1}F_{x,y}(g_s)=\Lambda_g(F_{x,y})
 \qquad(g\in H^\infty,\ x,y\in\mathcal H).
\end{equation}
We say that $\Psi\in\mathcal Y$ \emph{annihilates} $\mathcal S$ if
$\Lambda_g(\Psi)=0$ whenever $g(B)\in\mathcal S$. By~\eqref{pairing},
$F_{x,y}$ annihilates $\mathcal S$ if and only if
$y\perp\mathcal Sx$.

(\ref{re:power}) Let $g\in H^\infty_\Gamma$. Since
$|\co j(f)|\le\norm f_\infty$ for $f\in H^\infty$, we have
$\norm{B^j-g(B)}=\norm{z^j-g}_\infty\ge|\co j(z^j-g)|=1$. On the
other hand $\norm{B^j}\le1$. The assertion follows from
Proposition~\ref{dualprop}(\ref{du:alg}).

(\ref{re:inside}) A linear functional on $\cW(B)$ which is continuous
for the weak operator topology has the form
$g(B)\mapsto\sum_{i\le n}\ip{g(B)x_i}{y_i}=\Lambda_g(\Psi)$ with
$\Psi=\sum_{i\le n}F_{x_i,y_i}\in\mathcal Y$, and every element of
$\mathcal Y$ is of the form $F_{x,y}$, by
Proposition~\ref{dualprop}(\ref{du:fact}). Thus the map
$g\mapsto g(B)$ carries the weak-star topology of
$H^\infty=\mathcal Y^*$ to the weak operator topology of $\cW(B)$.
Hence $\wt{\mathcal S}=\{g\in H^\infty:g(B)\in\mathcal S\}$ is a
weak-star closed subspace, and by the Hahn--Banach theorem the
distance from $h\in H^\infty$ to $\wt{\mathcal S}$ is the supremum of
the numbers $|\Lambda_h(\Psi)|$, where $\Psi\in\mathcal Y$ annihilates
$\mathcal S$ and $\norm\Psi\le1$. Let $\Psi$ be such a functional and
let $\varepsilon>0$. By Proposition~\ref{dualprop}(\ref{du:fact}),
$\Psi=F_{x,y}$ with $\norm x^2=\norm y^2\le1+\varepsilon$. Then
$y\perp\mathcal Sx$, and for $R=h(B)$ we get
$|\Lambda_h(\Psi)|=|\ip{Rx}{y}|\le(1+\varepsilon)\,r_{\mathcal S}(R)$.
Since the calculus is isometric,
$\dist(R,\mathcal S)=\dist(h,\wt{\mathcal S})\le(1+\varepsilon)\,
r_{\mathcal S}(R)$.

(\ref{re:hyper}) Let $R$ be a bounded operator and
$b=r_{\mathcal S}(R)$. We use Step~3 of the proof of
Proposition~\ref{dualprop}, which we call the correction step.

\smallskip\noindent\emph{Step 1.} Let $\Psi\in\mathcal Y$ annihilate
$\mathcal S$. For pairs $x,y$ which remain bounded,
\begin{equation}\label{refl}
 |\ip{Rx}{y}|\le b\,\norm x\,\norm y+o(1)
 \qquad\text{as }\norm{F_{x,y}-\Psi}\to0 .
\end{equation}
Indeed, let $\Delta=\Psi-F_{x,y}$. If $\Delta=0$, then
$y\perp\mathcal Sx$ and $|\ip{Rx}{y}|\le b\norm x\norm y$. Otherwise
apply the correction step with the single entry $\Delta$, with $x,y$
among the old vectors and with the tolerance $\norm\Delta/6$.
By~\eqref{correction}, adding the two increments to $x$ and $y$ at
least halves the norm of $\Delta$. Repeat with the new pair of
vectors, keeping each increment orthogonal to all the preceding ones,
and stop if the functional becomes zero. In the limit this gives
vectors $u,v$ with
\[
 F_{x+u,y+v}=\Psi,\qquad
 \norm u^2,\ \norm v^2\le2\norm\Delta .
\]
Thus $(y+v)\perp\mathcal S(x+u)$, so that
$|\ip{R(x+u)}{y+v}|\le b\,\norm{x+u}\,\norm{y+v}$, and~\eqref{refl}
follows because $R$ is bounded.

\smallskip\noindent\emph{Step 2.} Let $x_i,y_i$, $1\le i\le n$, be
vectors such that $\Psi=\sum_iF_{x_i,y_i}$ annihilates $\mathcal S$.
We claim that
\begin{equation}\label{threeb}
 \Bigl|\sum_{i=1}^n\ip{Rx_i}{y_i}\Bigr|\le3b\sum_{i=1}^n\norm{x_i}\,\norm{y_i} .
\end{equation}
We may discard the pairs which contain the zero vector and rescale the
others so that $\norm{x_i}^2=\norm{y_i}^2=c_i$. Let $c=\sum_ic_i$.
Apply the correction step with $\Delta_{ik}=\delta_{ik}F_{x_i,y_i}$
and with all the vectors $x_i,y_k$ in $\mathcal Z$, letting the
tolerance tend to zero. The vectors $u_i,v_k$ which we obtain satisfy
$\norm{u_i}^2\le c_i$ and $\norm{v_i}^2\le c_i$, and they are
orthogonal to $\mathcal Z$. For both choices of the sign, the vectors
$x_i\pm u_i$ and $y_i\mp v_i$ have norm at most $(2c_i)^{1/2}$,
and $F_{x_i\pm u_i,\,y_i\mp v_i}$ tends to zero in norm,
by~\eqref{correction}. By Step~1 with $\Psi=0$,
$|\ip{R(x_i\pm u_i)}{y_i\mp v_i}|\le2bc_i+o(1)$. The half-sum of these
two numbers is $\ip{Rx_i}{y_i}-\ip{Ru_i}{v_i}$. Hence
\[
 \bigl|\ip{Rx_i}{y_i}-\ip{Ru_i}{v_i}\bigr|\le2bc_i+o(1).
\]
Next, for $\epsilon\in\{-1,1\}^n$ let
$u_\epsilon=\sum_i\epsilon_iu_i$ and $v_\epsilon=\sum_k\epsilon_kv_k$.
By orthogonality within each family, $\norm{u_\epsilon}^2\le c$ and
$\norm{v_\epsilon}^2\le c$. The functionals $F_{u_i,v_k}$ with
$i\ne k$ tend to zero, so that
$F_{u_\epsilon,v_\epsilon}\to\sum_iF_{x_i,y_i}=\Psi$ in norm. By
Step~1, $|\ip{Ru_\epsilon}{v_\epsilon}|\le bc+o(1)$. The mean of the
numbers $\ip{Ru_\epsilon}{v_\epsilon}$ over the $2^n$ choices of
$\epsilon$ is $\sum_i\ip{Ru_i}{v_i}$. Therefore
$|\sum_i\ip{Ru_i}{v_i}|\le bc+o(1)$, and~\eqref{threeb} follows.

\smallskip\noindent\emph{Step 3.} The space $\mathcal S$ is closed in
the weak-star topology of the algebra of all bounded operators. By
the Hahn--Banach theorem, $\dist(R,\mathcal S)$ is the supremum of
the numbers $|\sum_{i\ge1}\ip{Rx_i}{y_i}|$ over the sequences with
$\sum_i\norm{x_i}\norm{y_i}\le1$ such that
$\sum_i\ip{Sx_i}{y_i}=0$ for all $S\in\mathcal S$. Fix such
sequences and $t>0$, and choose $n$ with
$\sum_{i>n}\norm{x_i}\norm{y_i}<t$. The series $\sum_{i>n}F_{x_i,y_i}$
converges in $\mathcal Y$ to a functional of norm less than $t$,
which is equal to $F_{x_0,y_0}$ with $\norm{x_0}\norm{y_0}\le2t$, by
Proposition~\ref{dualprop}(\ref{du:fact}). By~\eqref{pairing},
$\sum_{i>n}\ip{Sx_i}{y_i}=\ip{Sx_0}{y_0}$ for every $S\in\cW(B)$.
Hence $F_{x_0,y_0}+\sum_{i\le n}F_{x_i,y_i}$ annihilates $\mathcal S$,
and~\eqref{threeb} gives
\[
 \Bigl|\sum_{i\ge1}\ip{Rx_i}{y_i}\Bigr|
 \le3b(1+2t)+3t\norm R .
\]
Letting $t\to0$ we obtain $\dist(R,\mathcal S)\le3b$.
\end{proof}

\subsection{The algebras and the lattices of the negative powers}
\begin{theorem}\label{negpowers}
Let $A$ be the operator constructed in the proof of
Theorem~\textup{\ref{inverse}}, and let $\mathcal C=\varrho A^{-1}$.
\begin{enumerate}[label=\textup{(\alph*)},ref=\alph*]
\item\label{np:comm} $\{A^k\}'=\{A^{-k}\}'=\cW(T)$ for every $k\ge1$.
Consequently no power $A^k$, $k\in\Z\setminus\{0\}$, has a non-trivial
closed hyperinvariant subspace. Moreover
$\cW(A^{-1})\subsetneq\cW(A)$.
\item\label{np:dual} Both $\mathcal C^n$ and $\mathcal C^{*n}$ tend strongly
to zero. The contraction $\mathcal C$ satisfies the hypotheses of
Proposition~\textup{\ref{dualprop}} with the dominating set
$\cN_\varrho=\{\lambda\in\C:\varrho<|\lambda|<1\}$. Hence
\[
 \cW(A^{-1})=\{h(\mathcal C):\ h\in H^\infty\},
\]
the map $h\mapsto h(\mathcal C)$ is a completely isometric isomorphism
of $H^\infty$ onto $\cW(A^{-1})$, and it maps $H^\infty_\Gamma$ onto
$\cW_\Gamma(A^{-1})$ for every additive submonoid $\Gamma$ of $\N_0$.
In particular $\cW(A^{-k})$ corresponds to the functions which are
power series in $z^k$. If $j\notin\Gamma$, then
$\dist(A^{-j},\cW_\Gamma(A^{-1}))=\varrho^{-j}$. Every linear subspace
of $\cW(A^{-1})$ which is closed in the weak operator topology is
hyperreflexive with constant at most $3$.
\item\label{np:lat} For positive integers $i$ and $j$,
$\Lat A^{-i}\subseteq\Lat A^{-j}$ if and only if $i$ divides $j$.
\item\label{np:int} There is a closed subspace $M$ of $H$ such that
$A^{-1}M\subsetneq M$ and $M\ominus A^{-1}M$ is infinite-dimensional.
\item\label{np:laurent} There are vectors $x,y\in H$ with
$\ip{\mathcal C^jx}{y}=0$ for $j\ge1$ and $\ip xy=1$. With
$u=\mathcal Cx$, the formula
\[
 \ip FG=\ip{F(A^{-1})u}{G(A^{-1})u}\qquad(F,G\in\cL)
\]
defines an inner product on the Laurent polynomials which has the
properties of Proposition~\textup{\ref{laurent}(\ref{la:model})}.
\item\label{np:spec} Let $h\in H^\infty$. The spectrum of
$h(\mathcal C)$ is the closure of $h(\cN_\varrho)$, and every point
of this set belongs to the essential spectrum of $h(\mathcal C)$. The
spectrum of $h(\mathcal C)$ in the Banach algebra $\cW(A^{-1})$ is
the closure of $h(\mathbb D)$.
\end{enumerate}
\end{theorem}

\begin{proof}
(\ref{np:comm}) By Theorem~\ref{inverse}(\ref{in:pos})
and~\eqref{algebras},
$\{A^k\}'=\{T^3\}'=\{T\}'=\cW(T)$, and an operator commutes with
$A^{-k}$ if and only if it commutes with $A^k$. A hyperinvariant
subspace of $A^{\pm k}$ is invariant under $T$, which is transitive.
The proof of Theorem~\ref{inverse} gives $A^{-1}\in\cW(T^3)=\cW(A)$.
The inclusion $\cW(A^{-1})\subseteq\cW(A)$ is strict since the two
operators have different invariant subspaces.

(\ref{np:dual}) Let $j\ge0$ and $f\in H_{n_j}$. Apply~(\ref{E3})
to $z^{-k_j}$ at all steps $i\ge j$. Summing and passing to the
strong limits of the inverses and their adjoints gives
\[
 \max\{\norm{\mathcal C^{k_j}f},\norm{\mathcal C^{*k_j}f}\}
 \le\bigl(\norm{(\varrho A_j^{-1})^{k_j}}
              +\varrho^{k_j}\bar\delta_j\bigr)\norm f
 \le(2^{-j}+\bar\delta_j)\norm f .
\]
Since $\mathcal C$ and $\mathcal C^*$ are contractions and $k_j\to\infty$,
the two sequences of powers converge strongly to zero on the dense
union of the spaces $H_n$, hence on $H$.

Let $\varrho<|\lambda|<1$. A subsequence of
$(\zeta_j)$ converges to $\varrho/\lambda$. Since
\[
 \mathcal C-\frac\varrho{\zeta_j}\,I
 =\frac\varrho{\zeta_j}\,A^{-1}(\zeta_jI-A),
\]
\eqref{inveig} gives
$\norm{(\mathcal C-(\varrho/\zeta_j)I)v_j}\le\bar\delta_j/\varrho$, and
the same bound for the adjoints. The vectors $v_j$ are orthonormal, so that they tend to zero
weakly. Thus the
corresponding subsequence of $(v_j)$ has the properties required in
Proposition~\ref{dualprop}. The assertions follow from
Proposition~\ref{dualprop}(\ref{du:calc}) and~(\ref{du:alg}) and from
Proposition~\ref{reflexive}(\ref{re:hyper}) and~(\ref{re:power}),
because $\cW_\Gamma(A^{-1})=\cW_\Gamma(\mathcal C)$ and
$A^{-j}=\varrho^{-j}\mathcal C^j$.

(\ref{np:lat}) is Proposition~\ref{dualprop}(\ref{du:lat}), and
(\ref{np:int}) is Corollary~\ref{infiniteindex}, since
$\mathcal CM=A^{-1}M$.

(\ref{np:laurent}) The functional $p\mapsto p(0)$ belongs to
$\mathcal Y$, and Proposition~\ref{dualprop}(\ref{du:fact}) gives $x$ and
$y$. The vector $u=\mathcal Cx$ is not zero, and the vectors
$A^{-j}u$, $j\ge0$, are orthogonal to $y\ne0$. Hence the closed linear
span $M$ of these vectors is a non-trivial closed invariant subspace
of $A^{-1}$. The operator $A$ is transitive, so that $u$ is cyclic
for $A$. As in the proof of Proposition~\ref{laurent}, with $A^{-1}$
in place of $A$ and $u$ in place of $e$, the map $F\mapsto F(A^{-1})u$
is injective on $\cL$ and has dense range. Multiplication by $z$
corresponds to $A^{-1}$, multiplication by $z^{-1}$ corresponds to
the transitive operator $A$, and the closure of $\cP$ corresponds to
$M$.

(\ref{np:spec}) Let $\lambda\in\cN_\varrho$, and let $(h_\nu)$ be
weakly null unit vectors as in Proposition~\ref{dualprop}, for
$\mathcal C$ and $\lambda$. By~\eqref{discdiv},
$(h(\mathcal C)-h(\lambda)I)h_\nu\to0$. Hence $h(\lambda)$ belongs to
the essential spectrum of $h(\mathcal C)$, which is closed. Conversely
let $w$ be a complex number outside the closure of $h(\cN_\varrho)$.
We may assume that $h$ is not constant. The function $h-w$ is bounded
away from zero on $\cN_\varrho$ and, by continuity, on the circle
$\{|z|=\varrho\}$. Hence its zeros in $\mathbb D$ form a finite
subset of the disc $\{|z|<\varrho\}$. Let $p$ be the monic polynomial
with these zeros, counted with multiplicities, and let $g=(h-w)/p$.
Then $g$ and $1/g$ belong to $H^\infty$, so that $g(\mathcal C)$ is
invertible. The operator $p(\mathcal C)$ is invertible as well,
because the zeros of $p$ do not belong to
$\sigma(\mathcal C)=\{\varrho\le|z|\le1\}$. Thus
$h(\mathcal C)-wI=p(\mathcal C)g(\mathcal C)$ is invertible. The last
assertion holds because $h\mapsto h(\mathcal C)$ is an isomorphism of
$H^\infty$ onto $\cW(A^{-1})$, and the spectrum of $h$ in the algebra
$H^\infty$ is the closure of $h(\mathbb D)$.
\end{proof}

\subsection{Proofs of Theorems~\ref{thm:inverse} and~\ref{thm:negative}}
Theorem~\ref{inverse} and parts~\textup{(\ref{np:dual})}
and~\textup{(\ref{np:lat})} of Theorem~\ref{negpowers} prove
Theorem~\ref{thm:inverse}. Part~\textup{(\ref{np:laurent})} gives the
corresponding inner product on $\cL$.

We turn to Theorem~\ref{thm:negative}. The contraction $\mathcal C$
has norm one, because its spectrum contains the unit circle.
Part~(\ref{II:alg}) is
Theorem~\ref{negpowers}(\ref{np:dual}). Indeed, for $i,j\ge1$ the
functions of $z^j$ are functions of $z^i$ if and only if $i$ divides
$j$. Part~(\ref{II:comm}) follows from
Theorem~\ref{negpowers}(\ref{np:comm}),
Theorem~\ref{inverse}(\ref{in:pos}) and~\eqref{algebras}.

Let $M$ be the subspace of Theorem~\ref{negpowers}(\ref{np:int}), and
let $\cE=M\ominus A^{-1}M$, which is a separable infinite-dimensional
Hilbert space. The map $L\mapsto L\ominus A^{-1}M$ is an isomorphism
of the lattice of the closed subspaces $L$ with
$A^{-1}M\subseteq L\subseteq M$ onto the lattice of all closed
subspaces of $\cE$. For such a subspace $L$ and for $k\ge1$ we have
$A^{-k}L\subseteq A^{-k}M\subseteq A^{-1}M\subseteq L$. This proves
part~(\ref{II:int}).

Corollary~\ref{allmonoids} gives the description of the monoids and
the necessity of the dimension formula in~(\ref{II:mon}). Conversely,
given $\Gamma\ne\{0\}$ and $1\le m\le\aleph_0$, we apply
Theorem~\ref{lattice}(\ref{la:mon}) to
$U=A^{-1}$, to the subspace $M$ and to a closed subspace $\cD$ of
$\cE$ of dimension $m$. The subspace $L=M_\Gamma$ is non-trivial, and
it has the properties stated in part~(\ref{II:mon}). This completes
the proof of Theorem~\ref{thm:negative}. \qed

\begin{remark}\label{bcprem}
The contraction $\mathcal C$ is completely non-unitary, because
$\mathcal C^{*k}\to0$ strongly, and by
Theorem~\ref{negpowers}(\ref{np:dual}) every point of the annulus
$\cN_\varrho$ belongs to its essential spectrum, as witnessed
by the weakly null approximate eigenvectors. Since this annulus is a
dominating set, $\mathcal C$
belongs to the class (BCP) of~\cite{FP}.
For the operators of this class, statements of the kind of
Proposition~\ref{dualprop}(\ref{du:fact}) and~(\ref{du:seq}) are
known from~\cite{FP} and the references given there. The theorem of
Bercovici, Foia\c{s}, Langsam and Pearcy~\cite{BFLP} gives reflexivity
of operators of class (BCP). Hyperreflexivity with constant at most
$3$ follows from a factorisation property of the kind established in
Step~3 of the proof of Proposition~\ref{dualprop}, by a theorem of
Bercovici~\cite[Theorem~3.1]{Ber}; for contractions of class $C_{00}$
with an isometric $H^\infty$ functional calculus, such as
$\mathcal C$, see Conway and Ptak~\cite[Theorem~3.2]{CP}, where the
subspaces are also treated. Proposition~\ref{reflexive} gives a direct
proof under the hypotheses of Proposition~\ref{dualprop}.
Part~(\ref{np:spec}) of Theorem~\ref{negpowers} shows that the
functional calculus sees two different spectra: already for $h(z)=z$
the spectrum of $\mathcal C$ is the closed annulus, whereas its
spectrum in the algebra $\cW(A^{-1})$ is the closed disc.
\end{remark}

\section{The real field}\label{realsec}

In this section we prove Theorem~\ref{thm:real}. We first show that
the vectors in Proposition~\ref{dualprop} can be taken real.

\subsection{Factorisation with real vectors}
Let $\mathcal H$ be a complex Hilbert space with an antilinear
isometric involution $x\mapsto\overline x$, and let
$\mathcal H_\R=\{x\in\mathcal H:\overline x=x\}$. Then
$\ip{\overline x}{\overline y}=\overline{\ip xy}$, and
$\mathcal H=\mathcal H_\R\oplus i\mathcal H_\R$. An operator $S$ on
$\mathcal H$ is \emph{real} if $S\overline x=\overline{Sx}$ for all
$x$. The adjoint of a real operator is real. For $p\in\mathcal A$ let
$p^\#(z)=\overline{p(\overline z)}$, and for $\Phi\in\mathcal A^*$ let
$\Phi^\#(p)=\overline{\Phi(p^\#)}$. The map $\Phi\mapsto\Phi^\#$ is an
antilinear isometric involution of $\mathcal A^*$, and
$\delta_\lambda^\#=\delta_{\overline\lambda}$, so that it maps
$\mathcal Y$ onto itself. We call $\Phi$ \emph{symmetric} if
$\Phi^\#=\Phi$. The evaluation $\delta_0$ and the coefficient
functionals are symmetric. If $B$ is a real contraction, then
$p^\#(B)\overline x=\overline{p(B)x}$, and therefore
\begin{equation}\label{sharp}
 F_{x,y}^\#=F_{\overline x,\overline y}\qquad(x,y\in\mathcal H).
\end{equation}
In particular $F_{x,y}$ is symmetric if $x,y\in\mathcal H_\R$.

\begin{proposition}\label{realfact}
Let $B$ and $\cN$ be as in Proposition~\textup{\ref{dualprop}}. Suppose
that $B$ is real and that the set $\cN\setminus\R$ is dominating. Let
$\Phi\in\mathcal Y$ be symmetric and let $\varepsilon>0$. Then the
orthogonal sequences $(x_i)$ and $(y_k)$ of
Proposition~\textup{\ref{dualprop}(\ref{du:seq})} can be chosen in
$\mathcal H_\R$.
\end{proposition}

\begin{proof}
We show that the correction step, Step~3 of the proof of
Proposition~\ref{dualprop}, can be carried out in $\mathcal H_\R$ at
the cost of a factor $1+\gamma$ in the two norm bounds, where
$\gamma>0$ is arbitrary. More precisely, let the functionals
$\Delta_{ik}$ be symmetric and let $\mathcal Z\subset\mathcal H_\R$.
We claim that there are vectors $u_i,v_k\in\mathcal H_\R$,
perpendicular to $\mathcal Z$ and orthogonal within each of the two
families, which satisfy the second line of~\eqref{correction} and
\[
 \norm{u_i}^2\le(1+\gamma)\sum_k\norm{\Delta_{ik}},\qquad
 \norm{v_k}^2\le(1+\gamma)\sum_i\norm{\Delta_{ik}} .
\]
Given the claim, Step~4 of that proof applies without change, since
the functionals $\delta_{ik}\Phi-F_{x_i,y_k}$ are symmetric when
$x_i,y_k\in\mathcal H_\R$; the factors $1+\gamma$ are absorbed by
taking $\gamma$ and the numbers $\eta_n$ small.

To prove the claim we use Step~2 for the dominating set
$\cN\setminus\R$ and approximate $\Delta_{ik}$ within $\eta/2$ by
$\sum_{a\in I_{ik}}c_a\delta_{\lambda_a}$, where
$\lambda_a\in\cN\setminus\R$ and
$\sum_{a\in I_{ik}}|c_a|\le\norm{\Delta_{ik}}$. Since $\Delta_{ik}$ is
symmetric, it is approximated within $\eta/2$ also by
\[
 \tfrac12\sum_{a\in I_{ik}}\bigl(c_a\delta_{\lambda_a}
 +\overline{c_a}\,\delta_{\overline{\lambda_a}}\bigr).
\]
Let $(h_\nu)$ be the weakly null sequence of unit vectors in the
hypothesis of Proposition~\ref{dualprop} for a non-real point
$\lambda\in\cN$. Since $B$ and $B^*$ are real, the vectors
$\overline{h_\nu}$ satisfy
$\norm{(B-\overline\lambda I)\overline{h_\nu}}\to0$ and
$\norm{(B^*-\lambda I)\overline{h_\nu}}\to0$. The identity
\[
 (\lambda-\overline\lambda)\ip{h_\nu}{\overline{h_\nu}}
 =\ip{(\lambda I-B)h_\nu}{\overline{h_\nu}}
 +\ip{h_\nu}{(B^*-\lambda I)\overline{h_\nu}}
\]
shows that $\ip{h_\nu}{\overline{h_\nu}}\to0$. Therefore we can choose
the unit vectors $h_a$ as in Step~3 with the following additional
properties: each $h_a$ is perpendicular to $\mathcal Z$ and to the
vectors $h_b$ and $\overline{h_b}$ for all the preceding indices $b$,
and $|\ip{h_a}{\overline{h_a}}|$ is as small as we wish. As
$\mathcal Z\subset\mathcal H_\R$, the vectors $\overline{h_a}$ are
then perpendicular to $\mathcal Z$ as well, and the pairs
$\{h_a,\overline{h_a}\}$ with different indices are mutually
orthogonal. Put
\[
 u_i=\sum_k\sum_{a\in I_{ik}}\frac1{\sqrt2}
 \Bigl(\frac{c_a}{\sqrt{|c_a|}}\,h_a
 +\frac{\overline{c_a}}{\sqrt{|c_a|}}\,\overline{h_a}\Bigr),
 \qquad
 v_k=\sum_i\sum_{a\in I_{ik}}\sqrt{\frac{|c_a|}2}\,
 \bigl(h_a+\overline{h_a}\bigr).
\]
These vectors belong to $\mathcal H_\R$, and the squares of their
norms are at most $(1+\gamma)\sum_{a}|c_a|$, the sum being taken over
the corresponding indices. By~\eqref{fact1} and~\eqref{sharp},
$F_{h_a,h_b}$ is arbitrarily close to $\delta_{ab}\delta_{\lambda_a}$
and $F_{\overline{h_a},\overline{h_b}}$ to
$\delta_{ab}\delta_{\overline{\lambda_a}}$, whereas
$F_{h_a,\overline{h_b}}$ and $F_{\overline{h_a},h_b}$ are arbitrarily
small, because $\ip{h_a}{\overline{h_b}}$ is zero for $a\ne b$ and
small for $a=b$. As in Step~3 we conclude that $F_{u_i,v_k}$ is
arbitrarily close to
$\frac12\sum_{a\in I_{ik}}(c_a\delta_{\lambda_a}
+\overline{c_a}\delta_{\overline{\lambda_a}})$, and that $F_{u_i,w}$
and $F_{w,v_k}$ are arbitrarily small for $w\in\mathcal Z$. This
proves the claim.
\end{proof}

\subsection{Proof of Theorem~\ref{thm:real}}
We use the conjugation of $H$ introduced in Section~\ref{model}. By
Theorem~\ref{inverse}(\ref{in:real}) the operators $A$ and $A^{-1}$
are real. Hence $A_\R$ is invertible, with inverse $A^{-1}|_{H_\R}$.
If $S$ is a real operator and $x,y\in H_\R$, then $\ip{Sx}{Sy}$ is
real, so that $\norm{S(x+iy)}^2=\norm{Sx}^2+\norm{Sy}^2$. Thus $S$ and
its restriction to $H_\R$ have the same norm. This gives the
assertions about the norms.

(\ref{III:pos}) Let $k\ge1$ and let $L$ be a closed subspace of
$H_\R$ which is invariant under $A_\R^k$. Then $L+iL$ is a closed
subspace of $H$ which is invariant under $A^k$. So it is $\{0\}$ or
$H$, and $L$ is $\{0\}$ or $H_\R$.

(\ref{III:neg}) and~(\ref{III:mon}). The contraction
$\mathcal C=\varrho A^{-1}$ is real, and by
Theorem~\ref{negpowers}(\ref{np:dual}) it satisfies the hypotheses of
Proposition~\ref{dualprop} with the open annulus $\cN_\varrho$. The
set $\cN_\varrho\setminus\R$ is dominating, by continuity. By
Proposition~\ref{realfact}, applied to $\Phi=\delta_0$, there are
sequences $(x_i)$ and $(y_k)$ in $H_\R$ such that
$\ip{\mathcal C^nx_i}{y_k}=1$ if $i=k$ and $n=0$, and
$\ip{\mathcal C^nx_i}{y_k}=0$ otherwise. Let $M$ be the closed real
linear span of the vectors $\mathcal C^nx_i$, $n\ge0$, $i\ge1$. As in
the proof of Corollary~\ref{infiniteindex}, $\mathcal CM\subsetneq M$
and $M\ominus\mathcal CM$ is infinite-dimensional. Moreover
$M\ne H_\R$, because $\mathcal CH_\R=H_\R$. Thus $A_\R^{-1}$ is
intransitive, $A_\R^{-1}M\subsetneq M$ and
$\dim(M\ominus A_\R^{-1}M)=\aleph_0$. The remaining assertions follow
from Theorem~\ref{lattice} and Corollary~\ref{allmonoids}, which are
valid over the real field, as in the proof of
Theorem~\ref{thm:negative}(\ref{II:mon}). \qed

\section{A transitive Ritt contraction with intransitive inverse}\label{rittsec}

In this section we prove Theorem~\ref{thm:ritt}. We fix
$0<\varrho<1$ and a proper closed arc $E$ of the unit circle $\bT$.
Subsections~\ref{ss:strip}--\ref{ss:spectrum} do not use
transitivity: there $G$ is a completely non-unitary contraction with
$\sigma(G)=E$.

\subsection{The spiral strip}\label{ss:strip}
For $u\ge0$ let
\[
 s(u)=1-(1-\varrho)\sqrt{\frac u{1+u}},\qquad
 \alpha(u)=\max\Bigl\{0,\ u-\frac1{1+u}\Bigr\},\qquad
 \alpha_k(u)=\max\Bigl\{\alpha(u),\ u-\frac\pi k\Bigr\}
\]
for integers $k\ge1$. The function $s$ is continuous and strictly
decreasing, $s(0)=1$ and $s(u)\to\varrho$ as $u\to\infty$. Moreover
$\alpha_1=\alpha$ and
\begin{equation}\label{width}
 u-\alpha_k(u)=\min\Bigl\{u,\ \frac1{1+u},\ \frac\pi k\Bigr\}
 \qquad(u\ge0).
\end{equation}
We define
\[
 \fS_k=\bigl\{s(u)e^{i\theta}:\ u>0,\ \alpha_k(u)<\theta<u\bigr\},\qquad
 \fV_k=\bigl\{z^k:\ z\in\fS_k\bigr\},\qquad\fS=\fS_1 .
\]
Thus $\fS$ is a strip in the annulus $\{\varrho<|z|<1\}$ which starts
at the point $1$, where it is very thin, winds infinitely often around
the origin and approaches the circle of radius $\varrho$. Its angular
width $u-\alpha(u)$ tends to zero as $u\to0$ and as $u\to\infty$. The
set $\fS_k$ is the part of $\fS$ which lies at angular distance less
than $\pi/k$ from the edge
\[
 \fC=\{s(u)e^{iu}:\ u\ge0\}.
\]

A bounded simply connected domain $V\subseteq\C$ is a
\emph{Carath\'eodory domain} if its boundary coincides with the
boundary of the unbounded component of $\C\setminus\overline V$.

\begin{lemma}\label{geometry}
Let $0<c<1$, let $\varsigma\colon[0,\infty)\to(c,1]$ be a continuous
strictly decreasing function with $\varsigma(0)=1$ and
$\varsigma(u)\to c$ as $u\to\infty$, and let $\alpha_0\le\beta_0$ be
continuous real functions on $[0,\infty)$ such that
$\alpha_0(0)=\beta_0(0)=0$, $0<\beta_0(u)-\alpha_0(u)\le\pi$ for
$u>0$, and $\beta_0(u)\to\infty$ as $u\to\infty$. Then
\[
 V=\{\varsigma(u)e^{i\theta}:\ u>0,\ \alpha_0(u)<\theta<\beta_0(u)\}
\]
is a Carath\'eodory domain, the map
$(u,\theta)\mapsto\varsigma(u)e^{i\theta}$ is injective on the set of
the pairs with $u>0$ and $\alpha_0(u)<\theta<\beta_0(u)$, and
\begin{equation}\label{closureV}
 \overline V=V\cup\{\varsigma(u)e^{i\alpha_0(u)}:u\ge0\}
 \cup\{\varsigma(u)e^{i\beta_0(u)}:u\ge0\}\cup\{z:|z|=c\}.
\end{equation}
\end{lemma}

\begin{proof}
The map $(u,\theta)\mapsto\log\varsigma(u)+i\theta$ is a
homeomorphism of the set of these pairs onto the region between the
graphs of two continuous functions over the interval $(\log c,0)$.
This region is a simply connected domain, and the exponential function
is injective on it, because its intersection with every vertical line
has length at most $\pi$. Hence $V$ is a simply connected domain, and
the map of the statement is injective.

Let $z$ be the limit of a sequence of points
$\varsigma(u_n)e^{i\theta_n}$ of $V$. If $(u_n)$ has a bounded
subsequence, then $z=\varsigma(u)e^{i\theta}$ with $u\ge0$ and
$\alpha_0(u)\le\theta\le\beta_0(u)$. Otherwise $|z|=c$. Conversely,
since $\beta_0$ is continuous and unbounded, every point of the circle
$\{|z|=c\}$ is a limit of points $\varsigma(u)e^{i\beta_0(u)}$. This
proves~\eqref{closureV}. It follows that $\C\setminus\overline V$ is
the union of the disc $\{|z|<c\}$ and of the set
\[
 V'=\{z:|z|>1\}\cup\{z:|z|=1,\ z\ne1\}\cup
 \{\varsigma(u)e^{i\theta}:\ u>0,\ \beta_0(u)<\theta<\alpha_0(u)+2\pi\}.
\]
The third set in this union is connected, and the points
$\varsigma(u)e^{i\pi}$ with small $u>0$ belong to it and tend to
$-1$. Hence $V'$ is connected. It is unbounded, and it is separated
from the disc $\{|z|<c\}$ by the circle $\{|z|=c\}\subseteq\overline V$.
So $V'$ is the unbounded component of $\C\setminus\overline V$. By
\eqref{closureV} every point of $\overline V\setminus V$ is a limit of
points of $V'$: for the two edges move the argument slightly out of
the interval $[\alpha_0(u),\beta_0(u)]$, the point $1$ is the limit of
the numbers $1+1/n$, and the points of the circle $\{|z|=c\}$ are
limits of points of the edges. Thus the boundary of $V$ is contained
in the boundary of $V'$. The reverse inclusion holds for every bounded
domain.
\end{proof}

By~\eqref{width}, Lemma~\ref{geometry} applies to $\fS_k$, with
$c=\varrho$, $\varsigma=s$, $\alpha_0=\alpha_k$ and $\beta_0(u)=u$,
and to $\fV_k$, with $c=\varrho^k$, $\varsigma=s^k$,
$\alpha_0=k\alpha_k$ and $\beta_0(u)=ku$. In these parametrisations
the map $z\mapsto z^k$ from $\fS_k$ to $\fV_k$ is
$(u,\theta)\mapsto(u,k\theta)$. Consequently
\begin{equation}\label{carat}
 \fS_k\text{ and }\fV_k\text{ are Carath\'eodory domains, and }
 z\mapsto z^k\text{ maps }\fS_k\text{ conformally onto }\fV_k,
\end{equation}
and the closure of $\fS$ is the union of $\fS$, of the two edges
$\fC$ and $\{s(u)e^{i\alpha(u)}:u\ge0\}$, and of the circle
$\{|z|=\varrho\}$.

\subsection{The conformal map and the operators}\label{ss:phi}
Let $\Omega=\{\log s(u)+i\theta:\ u>0,\ \alpha(u)<\theta<u\}$, so that
the exponential function maps $\Omega$ conformally onto $\fS$. The
boundary of $\Omega$ in the Riemann sphere consists of the point at
infinity and of the two arcs
\[
 \gamma_+=\{\log s(u)+iu:\ u\ge0\},\qquad
 \gamma_-=\{\log s(u)+i\alpha(u):\ u\ge0\},
\]
which have the common endpoint $0$, tend to infinity as $u\to\infty$
and are otherwise disjoint. Thus $\Omega$ is a Jordan domain in the
Riemann sphere. By the theorem of
Carath\'eodory~\cite[Theorem~2.6]{Pom}, every conformal map of
$\mathbb D$ onto $\Omega$ extends to a homeomorphism of
$\overline{\mathbb D}$ onto the closure of $\Omega$ in the sphere.
Composing with a conformal automorphism of $\mathbb D$, we obtain a
conformal map $\psi$ of $\mathbb D$ onto $\Omega$ whose extension,
still denoted by $\psi$, maps the arc $E$ onto
$\gamma_+\cup\{\infty\}$. Let $e_0$ and $e_\infty$ be the endpoints
of $E$ with $\psi(e_0)=0$ and $\psi(e_\infty)=\infty$, and let
\[
 \varphi=\exp\circ\,\psi .
\]

\begin{lemma}\label{phi}
The function $\varphi$ is a conformal map of $\mathbb D$ onto $\fS$.
It extends to a continuous function on
$\overline{\mathbb D}\setminus\{e_\infty\}$, still denoted by
$\varphi$, with the following properties.
\begin{enumerate}[label=\textup{(\alph*)},ref=\alph*]
\item\label{phi:edge} $\varphi$ maps $E\setminus\{e_\infty\}$ onto the
curve $\fC$, and $\varphi(e_0)=1$.
\item\label{phi:mod} $|\varphi(\zeta)|>\varrho$ for every
$\zeta\in\bT\setminus\{e_\infty\}$, and $|\varphi(z)|\to\varrho$ as
$z\to e_\infty$.
\item\label{phi:local} For every $k\ge1$ there is an open set
$\mathcal O_k\subseteq\C$ which contains $E$ and satisfies
$\varphi(\mathcal O_k\cap\mathbb D)\subseteq\fS_k$.
\end{enumerate}
\end{lemma}

\begin{proof}
(\ref{phi:edge}) follows from the definition.
For~(\ref{phi:mod}) note that
$\psi(\zeta)\in\gamma_+\cup\gamma_-$, so that $|\varphi(\zeta)|=s(u)$
for some finite $u\ge0$. If $z\to e_\infty$, then $\psi(z)\to\infty$
in the closure of $\Omega$. The finite points of this closure are of
the form $\log s(u)+i\theta$ with $0\le\theta\le u$, and their real
parts are bounded. Hence $u\to\infty$ and
$|\varphi(z)|=s(u)\to\varrho$.

(\ref{phi:local}) By~\eqref{width}, a point $s(u)e^{i\theta}$ of
$\fS$ which does not belong to $\fS_k$ satisfies
$\alpha(u)<\theta\le u-\pi/k$. This is possible only if
$\pi/k<\min\{u,1/(1+u)\}$, hence only if $\pi/k\le u\le k/\pi$. Thus
$\psi$ maps $\varphi^{-1}(\fS\setminus\fS_k)$ into the set
\[
 \{\log s(u)+i\theta:\ \pi/k\le u\le k/\pi,\
 \alpha(u)\le\theta\le u-\pi/k\},
\]
which is a compact subset of the closure of $\Omega$ and does not
meet $\gamma_+\cup\{\infty\}$. Its preimage under $\psi$ is a compact
subset of $\overline{\mathbb D}$ which does not meet $E$, and we let
$\mathcal O_k$ be the complement of this preimage.
\end{proof}

We recall the functional calculus of Sz.-Nagy and
Foia\c{s}~\cite[Chapter~III]{SN}. Let $G$ be a completely non-unitary
contraction. There is a unital algebra homomorphism $f\mapsto f(G)$
from $H^\infty$ into the bounded operators which extends the
polynomial functional calculus and has the following properties.
\begin{enumerate}[label=\textup{(C\arabic*)},ref=C\arabic*]
\item\label{C1} $\norm{f(G)}\le\norm f_\infty$.
\item\label{C2} As $t\uparrow1$, the operators $f_t(G)$, where
$f_t(z)=f(tz)$, converge to $f(G)$ in the strong operator topology.
Each $f_t(G)$ is the sum of a power series in $G$ which converges in
norm. In particular $f(G)\in\cW(G)$.
\item\label{C3} If $(f_n)$ is a bounded sequence in $H^\infty$ which
converges to $f$ pointwise on $\mathbb D$, then $f_n(G)\to f(G)$ in
the weak operator topology.
\end{enumerate}
A transitive contraction is completely non-unitary, since a unitary
operator is intransitive.

Now let $G$ be a completely non-unitary contraction with
$\sigma(G)=E$. The functions $\varphi$ and $\varrho/\varphi$ belong to
the unit ball of $H^\infty$, and we define
\begin{equation}\label{XB}
 X=\varphi(G),\qquad B=(\varrho/\varphi)(G).
\end{equation}
Thus $X$ and $B$ are commuting contractions in $\cW(G)$ with
$XB=\varrho I$. In particular $X$ is invertible and
$B=\varrho X^{-1}$.

\subsection{Recovering \texorpdfstring{$G$}{G} from the powers of \texorpdfstring{$X$}{X}}\label{ss:recover}
We use the following classical theorem of Farrell~\cite{Far}; see
also~\cite{RS} and~\cite[p.~521]{Sar}.

\begin{theorem}[Farrell]\label{farrell}
Let $V$ be a Carath\'eodory domain and let $f$ be a bounded
holomorphic function on $V$. There is a sequence of polynomials $p_n$
such that $\sup_V|p_n|\le\sup_V|f|$ for all $n$ and $p_n\to f$
pointwise on $V$.
\end{theorem}

The next lemma says that the weak convergence of $f_n(G)$ can be
tested near the spectrum of $G$. We need it because the functions to
which we apply it are not uniformly bounded on the whole disc.

\begin{lemma}\label{local}
Let $G$ be a completely non-unitary contraction, and let
$\mathcal O\subseteq\C$ be an open set which contains $\sigma(G)$.
Let $(f_n)$ be a sequence in $H^\infty$ which is uniformly bounded on
$\mathcal O\cap\mathbb D$ and tends to zero pointwise on
$\mathcal O\cap\mathbb D$. Then $f_n(G)\to0$ in the weak operator
topology.
\end{lemma}

\begin{proof}
Choose a smooth function $\chi\colon\C\to[0,1]$ with compact support
contained in $\mathcal O$ which is equal to $1$ on an open set
$\mathcal O'$ containing $\sigma(G)$. Let $dA$ be the area measure,
and for $z\in\C$ let
\[
 v_n(z)=\frac1\pi\int_{\mathbb D}\frac{f_n(w)\,\dbar\chi(w)}{z-w}\,dA(w).
\]
The functions $f_n\dbar\chi$ are uniformly bounded on $\mathbb D$, and
they vanish outside a compact subset of
$\mathcal O\setminus\mathcal O'$. Hence the functions $v_n$ are
continuous on $\C$ and uniformly bounded, they satisfy
$\dbar v_n=f_n\dbar\chi$ on $\mathbb D$ in the sense of distributions,
and they are holomorphic on $\mathcal O'$. By dominated convergence,
$v_n\to0$ pointwise on $\C$ and uniformly on the compact subsets of
$\mathcal O'$.

Let $h_n=\chi f_n-v_n$ on $\mathbb D$, where $\chi f_n$ is understood
to be zero outside $\mathcal O$. Then $\dbar h_n=0$, so that $h_n$ is
holomorphic. The functions $h_n$ are uniformly bounded and tend to
zero pointwise on $\mathbb D$. By~(\ref{C3}), $h_n(G)\to0$ in the weak
operator topology.

It remains to consider the functions $g_n=f_n-h_n\in H^\infty$, which
coincide with $v_n$ on $\mathcal O'\cap\mathbb D$. Choose an open set
$\mathcal O''$ with compact closure contained in $\mathcal O'$ such
that $\sigma(G)\subseteq\mathcal O''$, and a cycle $\gamma$ in
$\mathcal O''\setminus\sigma(G)$ which surrounds $\sigma(G)$ in
$\mathcal O''$. Fix $n$, and let $t<1$ be so close to $1$ that
$t\,\mathcal O''\subseteq\mathcal O'$. By~(\ref{C2}), the operator
$(g_n)_t(G)$ is the value at $G$ of the function $z\mapsto g_n(tz)$ in
the holomorphic functional calculus. Near $\sigma(G)$ this function
coincides with $z\mapsto v_n(tz)$, which is holomorphic on
$\mathcal O''$. Therefore
\[
 (g_n)_t(G)=\frac1{2\pi i}\int_\gamma v_n(tz)\,(zI-G)^{-1}\,dz .
\]
Letting $t\uparrow1$ and using~(\ref{C2}) once more we get
\[
 g_n(G)=\frac1{2\pi i}\int_\gamma v_n(z)\,(zI-G)^{-1}\,dz .
\]
Since $v_n\to0$ uniformly on $\gamma$, this gives
$\norm{g_n(G)}\to0$. Hence $f_n(G)=h_n(G)+g_n(G)\to0$ in the weak
operator topology.
\end{proof}

\begin{proposition}\label{recover}
Let $G$ be a completely non-unitary contraction with $\sigma(G)=E$,
and let $X=\varphi(G)$. Then $\cW(X^k)=\cW(G)$ for every $k\ge1$.
\end{proposition}

\begin{proof}
Since $X^k=\varphi^k(G)\in\cW(G)$, we have
$\cW(X^k)\subseteq\cW(G)$. For the reverse inclusion fix $k\ge1$.
By~\eqref{carat} the map $z\mapsto z^k$ has a holomorphic inverse
$b_k\colon\fV_k\to\fS_k$, and $\varphi^{-1}\circ b_k$ is a holomorphic
function on the Carath\'eodory domain $\fV_k$ with values in
$\mathbb D$. By Theorem~\ref{farrell} there are polynomials $p_n$ such
that $|p_n|\le1$ on $\fV_k$ and $p_n\to\varphi^{-1}\circ b_k$
pointwise on $\fV_k$. Let
\[
 f_n(z)=p_n\bigl(\varphi(z)^k\bigr)-z\qquad(z\in\mathbb D).
\]
Then $f_n\in H^\infty$ and $f_n(G)=p_n(X^k)-G$. Let $\mathcal O_k$ be
the open set of Lemma~\ref{phi}(\ref{phi:local}). For
$z\in\mathcal O_k\cap\mathbb D$ we have $\varphi(z)\in\fS_k$, hence
$\varphi(z)^k\in\fV_k$ and
$(\varphi^{-1}\circ b_k)(\varphi(z)^k)=z$. Therefore $|f_n|\le2$ on
$\mathcal O_k\cap\mathbb D$, and $f_n\to0$ pointwise on this set. By
Lemma~\ref{local}, $p_n(X^k)\to G$ in the weak operator topology. Thus
$G\in\cW(X^k)$.
\end{proof}

\subsection{The spectrum of \texorpdfstring{$X$}{X}}\label{ss:spectrum}
For $\zeta\in\bT$ let $p_\zeta(z)=(1+\overline\zeta z)/2$. Then
$|p_\zeta(z)|\le1$ for $z\in\overline{\mathbb D}$, with equality only
for $z=\zeta$. If $f$ is a bounded function on $\mathbb D$, then
\begin{equation}\label{peaking}
 \limsup_{n\to\infty}\,\sup_{z\in\mathbb D}\bigl|f(z)p_\zeta(z)^n\bigr|
 \le\limsup_{z\to\zeta,\ z\in\mathbb D}|f(z)| ,
\end{equation}
because $|p_\zeta|$ is bounded away from $1$ outside every
neighbourhood of $\zeta$.

\begin{proposition}\label{spectrum}
Let $G$ be a completely non-unitary contraction with $\sigma(G)=E$,
and let $X$ and $B$ be the operators~\eqref{XB}.
\begin{enumerate}[label=\textup{(\alph*)},ref=\alph*]
\item\label{sp:set} $\sigma(X)=\fC\cup\{z\in\C:\ |z|=\varrho\}$.
\item\label{sp:norms} $\norm X=1$, $\norm B=1$ and
$\norm{X^{-1}}=1/\varrho$.
\item\label{sp:eig} For every $\mu\in\fC$ there is a sequence $(h_i)$
of unit vectors such that $\norm{(X-\mu I)h_i}\to0$ and
$\norm{(X^*-\overline\mu I)h_i}\to0$.
\end{enumerate}
\end{proposition}

\begin{proof}
(\ref{sp:eig}) Let $\zeta\in E\setminus\{e_\infty\}$ and
$\mu=\varphi(\zeta)$. The point $\zeta$ belongs to the boundary of
$\sigma(G)$, so there are unit vectors $h_i$ with
$(G-\zeta I)h_i\to0$. Since $G$ is a contraction and $|\zeta|=1$,
\[
 \norm{(G^*-\overline\zeta I)h_i}^2
 \le2-2\Rea\bigl(\overline\zeta\ip{Gh_i}{h_i}\bigr)\longrightarrow0 .
\]
Let $p=p_\zeta$. Then $p(G)h_i-h_i\to0$ and $p(G)^*h_i-h_i\to0$, and
the same holds for the powers $p(G)^n$ and $p(G)^{*n}$ with $n$
fixed, because $\norm{p(G)}\le1$. The function $\varphi-\mu$ is
bounded by $2$ and tends to $0$ at $\zeta$, so that
$\varepsilon_n=\norm{(\varphi-\mu)p^n}_\infty\to0$
by~\eqref{peaking}. Now
\[
 \norm{(X-\mu I)h_i}\le\norm{\bigl((\varphi-\mu)p^n\bigr)(G)h_i}
 +\norm{(\varphi-\mu)(G)}\,\norm{h_i-p(G)^nh_i}
 \le\varepsilon_n+2\norm{h_i-p(G)^nh_i} .
\]
Letting $i\to\infty$ and then $n\to\infty$ we get
$(X-\mu I)h_i\to0$. The same argument applies to the adjoints.

(\ref{sp:set}) By~(\ref{sp:eig}) and
Lemma~\ref{phi}(\ref{phi:edge}), the curve $\fC$ is contained in
$\sigma(X)$. Its closure contains the circle $\{|z|=\varrho\}$; see
the proof of Lemma~\ref{geometry}. For the reverse inclusion note that $\cW(G)$ is
a commutative unital Banach algebra which contains $G$, $X$ and
$X^{-1}=\varrho^{-1}B$. Let $\lambda\in\sigma(X)$. Then
$X-\lambda I$ is not invertible in $\cW(G)$, so there is a character
$\omega$ of $\cW(G)$ with $\omega(X)=\lambda$. Let
$\zeta=\omega(G)$. If $\mu\notin E$, then $(G-\mu I)^{-1}$ is a limit
in norm of polynomials in $G$, by Runge's theorem, because
$\C\setminus E$ is connected. So $G-\mu I$ is invertible in $\cW(G)$
and $\zeta\ne\mu$. Hence $\zeta\in E$. Since
$\omega(p_\zeta(G))=1$, for every $f\in H^\infty$ and every $n\ge1$
we have
$|\omega(f(G))|=|\omega((fp_\zeta^n)(G))|\le\norm{fp_\zeta^n}_\infty$,
and~\eqref{peaking} gives
\begin{equation}\label{character}
 |\omega(f(G))|\le\limsup_{z\to\zeta,\ z\in\mathbb D}|f(z)|
 \qquad(f\in H^\infty).
\end{equation}
If $\zeta\ne e_\infty$, we apply~\eqref{character} to
$f=\varphi-\varphi(\zeta)$ and obtain
$\lambda=\varphi(\zeta)\in\fC$. If $\zeta=e_\infty$, we
apply~\eqref{character} to $f=\varphi$ and to $f=\varrho/\varphi$. By
Lemma~\ref{phi}(\ref{phi:mod}) we get $|\lambda|\le\varrho$ and
$|\omega(B)|\le1$. Since $\lambda\,\omega(B)=\varrho$, this gives
$|\lambda|=\varrho$.

(\ref{sp:norms}) The point $1=s(0)$ belongs to $\sigma(X)$, and $X$
is a contraction. Hence $\norm X=1$. The spectrum of
$B=\varrho X^{-1}$ contains the unit circle, by~(\ref{sp:set}), and
$B$ is a contraction. Hence $\norm B=1$ and
$\norm{X^{-1}}=1/\varrho$.
\end{proof}

\subsection{Proof of Theorem~\ref{thm:ritt}}\label{ss:rittproof}
Let $G$ be a transitive contraction with $\sigma(G)=E$, and let $X$
and $B$ be the operators~\eqref{XB}. Part~(\ref{IV:spec}) of the
theorem is contained in Proposition~\ref{spectrum}, and
part~(\ref{IV:pos}) is Proposition~\ref{recover}.

\smallskip\noindent\emph{The strip near the point $1$.} Let
$c_\varrho=4/(1-\varrho)^2$ and $c_\varrho'=1+4/(1-\varrho)$. We claim that,
for every $z$ in the closure of $\fS$,
\begin{equation}\label{stolz}
 \bigl|z-|z|\bigr|\le c_\varrho\,(1-|z|)^2,\qquad
 |1-z|\le(1-|z|)\bigl(1+c_\varrho(1-|z|)\bigr)\le c_\varrho'\,(1-|z|).
\end{equation}
If $|z|=\varrho$, then $|z-|z||\le2\le c_\varrho(1-\varrho)^2$.
Otherwise $z=s(u)e^{i\theta}$ with $u\ge0$ and $0\le\theta\le u$, and
$|z-|z||\le\min\{u,2\}$. Let $x=\sqrt{u/(1+u)}$, so that
$x=(1-s(u))/(1-\varrho)$ and $u=x^2/(1-x^2)$. If $x^2\le1/2$ then
$u\le2x^2$, and if $x^2>1/2$ then $2<4x^2$. In both cases
$\min\{u,2\}\le4x^2=c_\varrho(1-|z|)^2$. This is the first inequality
in~\eqref{stolz}. The second one follows from
$|1-z|\le(1-|z|)+|z-|z||$ and $1-|z|\le1-\varrho$.

\smallskip\noindent\emph{The Ritt property.} Let $|\lambda|>1$ and
$z\in\fS$. By~\eqref{stolz},
\[
 |\lambda-1|\le|\lambda-z|+c_\varrho'(1-|z|)\le(1+c_\varrho')\,|\lambda-z| ,
\]
because $1-|z|\le|\lambda|-|z|\le|\lambda-z|$. Hence the function
$(\lambda-1)/(\lambda-\varphi)$ belongs to $H^\infty$ and has norm at
most $1+c_\varrho'$. Its value at $G$ is $(\lambda-1)(\lambda I-X)^{-1}$.
By~(\ref{C1}),
\[
 \sup_{|\lambda|>1}|\lambda-1|\,\norm{(\lambda I-X)^{-1}}\le1+c_\varrho'
 =2+\frac4{1-\varrho}.
\]
Now fix $j\ge1$, and let
\[
 \mu_n=\max_{0\le x\le1}x^n(1-x)^j
 =\Bigl(\frac n{n+j}\Bigr)^{n}\Bigl(\frac j{n+j}\Bigr)^{j},
 \qquad\text{so that}\quad n^j\mu_n\longrightarrow\Bigl(\frac je\Bigr)^j .
\]
By~(\ref{C1}),
$\norm{X^n(I-X)^j}\le\sup_{z\in\fS}|z|^n|1-z|^j$. Let $0<\eta<1$. If
$z\in\fS$ and $1-|z|\le\eta$, then
$|z|^n|1-z|^j\le(1+c_\varrho\eta)^j\mu_n$ by~\eqref{stolz}. If
$1-|z|>\eta$, then $|z|^n|1-z|^j\le2^j(1-\eta)^n$. Hence
$\limsup_nn^j\norm{X^n(I-X)^j}\le(1+c_\varrho\eta)^j(j/e)^j$, and we
let $\eta\to0$. For the lower bound let $n$ be so large that
$x_n=n/(n+j)\ge\varrho$. By Proposition~\ref{spectrum} the spectrum of
$X$ contains a point $z_n$ of modulus $x_n$. By the spectral mapping
theorem, $z_n^n(1-z_n)^j$ belongs to the spectrum of $X^n(I-X)^j$, and
$|1-z_n|\ge1-x_n$. Hence $\norm{X^n(I-X)^j}\ge\mu_n$.

\smallskip\noindent\emph{Strong stability.} For $j=1$ we get
$\norm{X^n(I-X)}\to0$. The operators $I-X$ and $I-X^*$ have dense
range, because $X$ is transitive and $X\ne I$. Since $\norm{X^n}\le1$
and $\norm{X^{*n}(I-X^*)}=\norm{X^n(I-X)}$, it follows that $X^n\to0$
and $X^{*n}\to0$ strongly. This completes the proof
of~(\ref{IV:ritt}). Similarly, by~(\ref{C1}),
\[
 \norm{B^n(e_\infty I-G)}\le
 \sup_{z\in\mathbb D}\,|e_\infty-z|\,\varrho^n|\varphi(z)|^{-n} .
\]
Let $\delta>0$. By Lemma~\ref{phi}(\ref{phi:mod}), $|\varphi|/\varrho$
is a continuous function on the compact set
$\{z\in\overline{\mathbb D}:|z-e_\infty|\ge\delta\}$ with values
greater than $1$. Hence the supremum is at most
$\max\{\delta,2q^{-n}\}$ with some $q>1$, and
$\norm{B^n(e_\infty I-G)}\to0$. The operators $e_\infty I-G$ and its
adjoint have dense range, because $G$ is transitive. As before,
$B^n\to0$ and $B^{*n}\to0$ strongly.

\smallskip\noindent\emph{The negative powers.} We verify the
hypotheses of Proposition~\ref{dualprop} for the contraction $B$ and
the set
\[
 \cN=\{\varrho/\mu:\ \mu\in\fC\}
 =\bigl\{\varrho\,s(u)^{-1}e^{-iu}:\ u\ge0\bigr\}\subseteq\mathbb D .
\]
Let $\mu\in\fC$ and let $(h_i)$ be the unit vectors of
Proposition~\ref{spectrum}(\ref{sp:eig}). Since
$B-(\varrho/\mu)I=(\varrho/\mu)X^{-1}(\mu I-X)$, we have
$(B-(\varrho/\mu)I)h_i\to0$, and in the same way
$(B^*-(\varrho/\overline\mu)I)h_i\to0$. The transitive operator $X$
has no eigenvalues. Hence every weak limit point of the sequence
$(h_i)$ is zero, and a subsequence tends to zero weakly. It remains to
show that $\cN$ is dominating. Let $h\in H^\infty$. By Fatou's
theorem, $h$ has radial limits $h^*(\zeta)$ at almost every point
$\zeta\in\bT$, and $\norm h_\infty$ is the essential supremum of
$|h^*|$. For $\zeta=e^{-i\theta_0}$ the points
$\varrho\,s(u_n)^{-1}\zeta$ with $u_n=\theta_0+2\pi n$ belong to
$\cN$, lie on the radius through $\zeta$ and tend to $\zeta$. Hence
$\sup_{\cN}|h|\ge|h^*(\zeta)|$ for almost every $\zeta$, and
$\sup_{\cN}|h|=\norm h_\infty$.

Thus Proposition~\ref{dualprop}, Corollary~\ref{infiniteindex} and
Proposition~\ref{reflexive} apply to $B=\varrho X^{-1}$, and
$\cW_\Gamma(X^{-1})=\cW_\Gamma(B)$. They give the assertions
of~(\ref{IV:neg}) which correspond to parts~(\ref{II:alg})
and~(\ref{II:int}) of Theorem~\ref{thm:negative}, with the same
proofs as in Section~\ref{negative}. In particular $X^{-1}$ is
intransitive, and so is every negative power of $X$. Since all the
positive powers of $X$ are transitive, the assertions which
correspond to Theorem~\ref{thm:negative}(\ref{II:mon}) follow from
Corollary~\ref{allmonoids} and Theorem~\ref{lattice}. \qed

\begin{remark}\label{rittrem}
(a) The commutants do not distinguish the two sides here either:
$\{X^k\}'=\{G\}'$ for every $k\in\Z\setminus\{0\}$, by
Proposition~\ref{recover}, whereas
$\cW(X^{-1})\subsetneq\cW(X)=\cW(G)$.

\smallskip\noindent
(b) The lower bound for $n^j\norm{X^n(I-X)^j}$ uses only the fact that
the spectrum of $X$ contains a point of every modulus between
$\varrho$ and $1$. For $j=1$ the limit $1/e$ is the smallest possible
one for a transitive operator whose spectral radius is equal to one,
by~\cite[Theorem~3.1]{KMOT}; see the Introduction.

\smallskip\noindent
(c) The same method gives the norms of all the differences of two
powers of $X$. For integers $1\le n<m$ let
\[
 \mu_{n,m}=\max_{0\le x\le1}\,(x^n-x^m)
 =\Bigl(1-\frac nm\Bigr)\Bigl(\frac nm\Bigr)^{n/(m-n)} .
\]
The maximum is attained at the point $x_{n,m}=(n/m)^{1/(m-n)}$, and
$\mu_{n,n+1}$ is the number $\mu_n$ of the proof above for $j=1$. Then
\begin{equation}\label{second}
 \norm{X^n-X^m}\le\mu_{n,m}+\frac{8c_\varrho}n\quad(1\le n<m),
 \qquad
 \norm{X^n-X^m}\ge\mu_{n,m}\quad\text{if }x_{n,m}\ge\varrho .
\end{equation}
Indeed, let $z$ belong to the closure of $\fS$ and let $x=|z|$.
By~\eqref{stolz},
\[
 |z^n-x^n|\le nx^{n-1}\,|z-x|\le c_\varrho\,nx^{n-1}(1-x)^2
 \le\frac{4c_\varrho}n ,
\]
because the maximum of $x^{n-1}(1-x)^2$ on $[0,1]$ is at most
$4/(n+1)^2$. Hence
$|z^n-z^m|\le(x^n-x^m)+4c_\varrho/n+4c_\varrho/m$, and the first
inequality in~\eqref{second} follows from~(\ref{C1}). If
$x_{n,m}\ge\varrho$, then the spectrum of $X$ contains a point $z$ of
modulus $x_{n,m}$, by Proposition~\ref{spectrum}. The number $z^n-z^m$
belongs to the spectrum of $X^n-X^m$, and
$|z^n-z^m|\ge x_{n,m}^n-x_{n,m}^m=\mu_{n,m}$. This is the second
inequality.

Now let $1<\beta<\infty$ and let $(m_n)$ be a sequence of integers
with $m_n/n\to\beta$. Then $x_{n,m_n}\to1$, and~\eqref{second} gives
\[
 \lim_{n\to\infty}\norm{X^n-X^{m_n}}
 =\max_{0\le v\le1}\,(v-v^\beta)
 =(\beta-1)\,\beta^{-\beta/(\beta-1)} .
\]
For instance $\norm{X^n-X^{2n}}\to1/4$. The numbers $\mu_{n,m}$ and
their limits are the constants of~\cite[Theorems~2.2 and~4.7,
Corollary~4.10]{KMOT}. It is proved there that an operator $T$ with
$\sigma(T)=\{1\}$ and $\norm{T^n-T^m}\le\mu_{n,m}$ for some $n<m$
satisfies $\norm{T-I}\le1-x_{n,m}$, and that $T=I$ if
$\liminf\norm{T^n-T^m}<(\beta-1)\beta^{-\beta/(\beta-1)}$ as
$n\to\infty$ and $m/n\to\beta$. The spectrum of $X$ is not a single
point, so these results do not apply to $X$. Nevertheless the
operator $X$ attains the same constants.
\end{remark}

\section*{AI disclosure}
The authors used several large language models to study the coupled-block construction and the construction of \cite{BO}, to discuss the present counterexamples and in preparing
the manuscript. The authors take full responsibility for all arguments, statements, and conclusions in the paper.

\section*{Acknowledgements}
The authors acknowledge the support of
CDP C2EMPI and institutional partners for the R-CDP-24-004-C2EMPI
project, the EU-COST actions and EPSRC (grant EP/Y008375/1).

\end{document}